\documentclass[12pt]{article}
\usepackage[a4paper,margin=1in,footskip=0.25in]{geometry}
\usepackage{verbatim}
\usepackage[utf8]{inputenc}
\usepackage{amsmath,amssymb,amsthm}
\usepackage{tikz-cd}
\usepackage{pgfplots}
\pgfplotsset{compat=1.11}
\usepgfplotslibrary{fillbetween}
\usetikzlibrary{intersections}
\usepackage{bbm}
\usepackage{hyperref}
\usepackage{comment}
\usepackage{stmaryrd}
\usepackage[new]{old-arrows}
\usepackage{graphicx}
\graphicspath{ {./Images/} }
\usepackage{todonotes}
\usepackage{enumerate}
\usepackage{multicol}

\usepackage [english]{babel}
\usepackage [autostyle, english = american]{csquotes}
\MakeOuterQuote{"}

\newif\ifMapFigure
\MapFigurefalse

\numberwithin{equation}{section}

\theoremstyle{definition}
\newtheorem*{definition}{Definition}
\newtheorem{remark}{Remark}[section]

\newtheorem{claim}{Claim}
\newtheorem{theorem}{Theorem}[section]

\newtheorem{appendix theorem}{Theorem}[section]
\newtheorem{appendixcorollary}{Corollary}[section]

\newtheorem{proposition}{Proposition}[section]
\newtheorem{lemma}{Lemma}[section]
\newtheorem{corollary}{Corollary}[section]
\newtheorem{conjecture}{Conjecture}
\newtheorem*{theorem*}{Theorem}

\newcommand{\Gauss}{\mathcal G}

\newcommand{\bldx}{p}
\newcommand{\bldy}{q}

\newcommand{\recurRegion}{\mathcal{R}_\lambda}

\newcommand{\outerSpace}{\mathcal{O}_\lambda}
\newcommand{\boundedLocus}{\Lambda^{\mathrm{bnd}}_\lambda}
\newcommand{\stableCone}{C^s_\lambda}

\newcommand{\multicomposition}[3][\alpha]{\Psi^{#1}_{[{#2}:{#3}]}}

\newcommand{\multicompshort}[1][n]{\Psi^{\alpha}_{#1}}

\newcommand{\ii}{\mathrm{i}}

\newcommand{\PROJECTION}{\Pi}
\newcommand{\HORIZONTAL}{\mathbb{H}}
\newcommand{\VERTICAL}{\mathbb{V}}
\newcommand{\INITIALLINE}[1][]{\Gamma_{\lambda%
\if\relax\detokenize{#1}\relax\else, #1\fi%
}}

\pgfdeclarelayer{bg}
\pgfsetlayers{bg,main}

\begin{document}
\title{Almost-Sure Constancy for the Dimensions of the Spectra of Bounded-Type Sturmian Hamiltonians}
\author{Seung uk Jang, Alexandro Luna}
\date{}
\maketitle

\begin{abstract}
We study the spectrum $\Sigma_{\lambda,\alpha}$ of the Sturmian Hamiltonian for irrational parameters $\alpha$ of bounded type. Consider the Gauss map $\Gauss(\alpha)=\{1/\alpha\}$ acting on the set of such $\alpha$'s, and let $\mu$ be an ergodic $\Gauss$-invariant measure supported on this set of bounded-type irrationals. We show that for any $\lambda>0$, the Hausdorff dimension $\dim_H\Sigma_{\lambda,\alpha}$ is constant for $\mu$-almost all~$\alpha$. 

Our methods are dynamical and rely on the so-called trace map formalism. Namely, we use a recent cone field construction by Gorodetski--Jang--Kleptsyn that is invariant for all trace maps to develop a stable manifold theory for a non-stationary system involving any finite collection of these maps. 
\end{abstract}

\section{Introduction}

The object of study is the class of bounded self-adjoint discrete Schr\"odinger operators given by $H_{\lambda, \alpha, \omega}: \ell^2(\mathbb{Z})\to \ell^2(\mathbb{Z})$ via
$$\left[H_{\lambda,\alpha,\omega}u\right](n)= u(n+1)+u(n-1)+\lambda\chi_{[1-\alpha, 1)}\left(\omega+n\alpha \ (\mathrm{mod} \ 1)\right)u(n),$$
where $\lambda>0$, $\alpha\in(0,1)$ is irrational, $\omega\in S^1$, and $S^1:=\mathbb R/\mathbb Z$ is the circle. The term $v(n):=\lambda\chi_{[1-\alpha,1)}(\omega+n\alpha\pmod{1})$ generates a \emph{Sturmian} sequence (see~\cite{D2017}) and this choice of potential has been a leading choice of model used to understand electronic properties of quasicrystals (see survey~\cite{D2017}, pioneering works~\cite{KKT1983, BIST1989}, and references therein). It is known from the general theory of discrete one-dimensional ergodic Schr\"odinger operators (see, for example, \cite[Theorem~4.9]{DF2022}) that the spectrum of $H_{\lambda,\alpha,\omega}$ is independent of $\omega$, and henceforth will be denoted by $\Sigma_{\lambda,\alpha}$. From Bellissard et al.~\cite{BIST1989}, we know that $\Sigma_{\lambda,\alpha}$ is a Cantor set of Lebesgue measure zero for each $\lambda>0$ and irrational $\alpha\in(0,1)$. 

Naturally, the fractal dimension of $\Sigma_{\lambda,\alpha}$ and its dependence on parameters $\lambda$ and $\alpha$ have been studied extensively. Various results concerning such operators and the asymptotics of the dimensions of their spectra as functions of $\lambda$ have been considered in~\cite{DG2011, M2014, LQW2014, Lu2025, CQ2023}. Bounds concerning the dimension of such spectra and dependence on $\alpha$ were investigated in~\cite{LW2004, LPW2007}. In applications, the dimension of the spectrum gives information about the solution to the time-dependent Schr\"odinger equation $i\partial_t\phi=H_{\lambda,\alpha,\omega}\phi$ \cite{JL1996, L1996}.

Our main concern is with the following conjecture, which was posed by J. Bellissard in the 1980s.
\begin{conjecture}
For each $\lambda>0$, the map $\alpha\mapsto \dim_H\Sigma_{\lambda,\alpha}$ is constant for Lebesgue almost every $\alpha\in(0,1).$
\end{conjecture}

This conjecture was first proved under the assumption that $\lambda\geq 24$ by D. Damanik and A. Gorodetski in~\cite{DG2015}. In~\cite{CQ2023}, J. Cao and Y. Qu improved this result by showing that the associated density of states measure is exact dimensional for Lebesgue almost every $\alpha$ and that the almost-sure Hausdorff dimension of the spectrum corresponds with its box-counting dimension, but again under the assumption that $\lambda\geq 24$. The main approach in these works uses the methods of periodic approximation, first introduced by Raymond~\cite{BBBRT2024, R1997}, to show that the map $\alpha\mapsto \dim_H\Sigma_{\lambda,\alpha}$ is invariant under the \emph{Gauss map}
\begin{equation}
    \mathcal G(\alpha):=\frac1\alpha-\left\lfloor\frac1\alpha\right\rfloor
\end{equation}
so that by ergodicity, it is constant almost everywhere on $(0,1)\setminus \mathbb Q$ with respect to the \emph{Gauss measure}
\begin{equation}
    A\mapsto \frac{1}{\log 2}\int_A\frac{1}{1+x}dx,
\end{equation}
and hence with respect to the Lebesgue measure as well. The main idea is to approximate the irrational $\alpha$ by its partial continued fractions, and analyze the spectra of the Sturmian Hamiltonian generated by these rational rotations. The spectra of these operators are finite collections of compact intervals, and, roughly speaking, one is able to approximate $\Sigma_{\lambda,\alpha}$ by these rational spectra. 

This method of periodic approximation has also been investigated in the small coupling regime. In the work of R. Band, S. Beckus, and R. Loewy~\cite{BBL}, the combinatorial structure of the so-called spectral bands were explicitly calculated, for all $\lambda$, in order to prove the Dry-Ten Martini Problem for Sturmian Hamiltonians. That is, all of the spectral gaps of the spectrum of a Sturmian Hamiltonian, deemed possible by the gap labeling theorem, are open. 

However, this technology has not yet been advanced to handle Bellissard's conjecture in a small coupling regime, and not even partial results are known in this case. The main obstruction is that while the combinatorial structure of these spectral bands is well-understood, there are not proper estimates of the lengths of such bands that allow one to study the dimension of such spectra in the same manner as it is done for large couplings in~\cite{LQW2014, DG2015, CQ2023}.
 
In this paper, we prove a version of Bellissard's conjecture for irrationals of bounded type for all couplings $\lambda$. This will be based on a different dynamical approach that should be a novel method in the further study of spectral properties of Sturmian Hamiltonians.

\subsection{Main Results}
We prove the following theorem.
\begin{theorem}\label{theorem spectra are diffeomorphic}
    Let $\lambda>0$ and $\alpha\in (0,1)$ be an irrational of bounded type. Then, the spectra $\Sigma_{\lambda, \alpha}$ and $\Sigma_{\lambda, \Gauss(\alpha)}$ have the same Hausdorff dimension.
\end{theorem}
 
Given a set $\mathcal A\subset \mathbb N$, we let
\begin{equation}
\label{e: type A irrational numbers}
    Y_{\mathcal A}:=\{\alpha=[a_1,a_2,\dots] \in (0,1)\setminus \mathbb Q : a_i\in\mathcal A \ \text{for all} \ i\},
\end{equation}
and call elements of $Y_{\mathcal A}$ \emph{type $\mathcal{A}$} irrational numbers. Now, as a consequence, one obtains the following theorem.
\begin{theorem}\label{theorem almost sure constancy}
    Let $\mathcal A\subset \mathbb N$ be finite and let $\mu$ be a $\Gauss\restriction_{Y_{\mathcal A}}$-invariant ergodic measure on this set. Then, for all $\lambda>0$, the Hausdorff dimension $\dim_H\Sigma_{\lambda,\alpha}$ is constant for $\mu$-a.e. $\alpha$.
\end{theorem}

Our approach relies on the so-called method of \emph{trace map formalism}. Many results concerning the spectral properties of this operator have been derived by studying the hyperbolic behavior of these so-called \emph{trace maps}~\cite{C1986, Cantat2009, DG2009, DG2011, M2014, P2015, DGY2016, Lu2025}.

\subsection{Sketch of the Proof and Outline of the Paper}

Here, we give an outline of the structure of the paper and a rough sketch of the argument, along with some historical context concerning the relevant dynamical techniques. 

Section~\ref{Preliminaries} is dedicated to preliminaries and relating the spectrum $\Sigma_{\lambda,\alpha}$ to a non-stationary dynamical system of hyperbolic diffeomorphisms. The spectrum $\Sigma_{\lambda,\alpha}$ can be characterized by the dynamics of the so-called \emph{trace maps} (see \eqref{trace map equation} for their formulas). That is, we will consider a specific collection of polynomial maps $T_a:\mathbb R^3\rightarrow\mathbb R^3$, $a\in \mathbb N$, and a family of Markov surfaces $\{S_\lambda\}_{\lambda>0}$, that are invariant under each map $T_a$ for any fixed $\lambda$. Further, there is an affine curve $\gamma_\lambda:\mathbb R\rightarrow S_\lambda$, referred to as the \emph{line of initial conditions}, for which the spectrum $\Sigma_{\lambda,\alpha}$ is affine equivalent to the set of points on $\gamma_\lambda$ whose orbits are bounded under a non-stationary iteration of trace maps. The exact maps iterated are coded by the continued fraction expansion of $\alpha=[a_1,a_2,\dots]$ where an element $E$ is in the spectrum $\Sigma_{\lambda,\alpha}$ if and only if the sequence $\left(T_{a_n}\circ\cdots\circ T_{a_1}\left(\gamma_\lambda(E)\right)\right)$ is bounded~\cite{BIST1989, D2000}. In other words, the spectrum $\Sigma_{\lambda,\alpha}$ is diffeomorphic to the set $\gamma_\lambda(\mathbb R)\cap \boundedLocus(\alpha)$, where 
\begin{equation}
    \boundedLocus\left(\alpha \right):= \left\{\bldx\in S_\lambda : \left(T_{a_n}\circ\cdots\circ T_{a_1}(\bldx)\right)_{n\in\mathbb{N}} \ \text{is bounded} \right\},
\end{equation}
and in particular, these sets have the same dimension. Section \ref{ss: Trace Maps, Markov Surfaces, Bounded loci} is dedicated to formally introducing these objects and their connection to the spectrum $\Sigma_{\lambda,\alpha}$. 

It is known that, individually, each trace map $T_a\restriction_{S_\lambda}$ is hyperbolic when restricted to its non-wandering set in $S_\lambda$ \cite{Cantat2009,DG2009,C1986}. So for an irrational $\alpha$ of, say, quadratic type, for which its continued fraction expansion is eventually periodic, many tools from the classical theory of surface hyperbolic diffeomorphisms, such as stable manifold theory, have been useful in deriving properties about the related spectrum $\Sigma_{\lambda,\alpha}$ \cite{DG2009, DG2011, DG2012, M2014, P2015, DGY2016}. 

In light of this dynamical connection, investigating a spectrum $\Sigma_{\lambda,\alpha}$ for a wider class of irrationals $\alpha$ through the trace map formalism amounts to the study of a non-stationary (or non-autonomous) dynamical model of these maps. However, up until recently, not much has been known about the simultaneous hyperbolicity of the maps, or about the non-stationary dynamics of them. In a small coupling regime (i.e., when $\lambda$ is small), such non-stationary dynamics were investigated in~\cite{Lu2025} but not in a sufficiently general context to derive further spectral properties, such as the dimension invariance raised in Theorem~\ref{theorem spectra are diffeomorphic}. The most significant recent breakthrough is due to A. Gorodetski, S. Jang, and V. Kleptsyn in~\cite{GJK}, where a common stable invariant cone field was constructed for all of the trace maps. Namely, they prove
\begin{theorem}[{\cite[Theorems~1.2 and~1.3]{GJK}}]\label{t: informal cone invariance from GJK}
   For each $\lambda>0$, there exists a continuous cone field $\stableCone\subset TS_\lambda$, defined on an open set of the form
   \[\{|x|<2+\epsilon\}\cup\{|y|<2+\epsilon\}\subset S_\lambda\]
   such that, for any integers $a,b\geq 1$, the pullback cone field 
   $D(T_a\circ T_b)^{-1}\left(\stableCone\right)$ is strictly included in $\stableCone$, wherever both fields are defined.
\end{theorem}

When $\alpha=[a_1,a_2,...]$ is an irrational of bounded type, describing the set $\boundedLocus(\alpha)$ amounts to studying non-stationary dynamics of the finite collection of maps $\{T_a: a=a_i \ \text{for some} \ i\}$, and the cone invariance in Theorem~\ref{t: informal cone invariance from GJK} gives rise to a (uniform) common cone condition for this finite collection of maps. In Subsections~\ref{ss:Cone Field Definition Subsection} and~\ref{ss: Invariant Cone Field of the Trace Maps}, we describe formal notions of cone fields and cone conditions, the construction of the cone field $\stableCone$, and the consequences that are implied for a non-stationary system involving finitely many trace maps. 

Given this cone condition and cone field construction, under the bounded type assumption, we are able to generalize various tools from stable manifold theory, to our non-stationary setting, in order to prove Theorem~\ref{theorem spectra are diffeomorphic}. Roughly speaking, in the context of the trace map model, we show that the set $\boundedLocus(\Gauss(\alpha))$ is a collection of disjoint one-dimensional $C^1$ curves (stable manifolds), and these curves are tangent to the stable cone field $\stableCone$, wherever it is defined. As a further consequence of the cone field construction, we know that the curves $\gamma_\lambda(\mathbb R)$ and $T_{a_1}\left(\gamma_\lambda(\mathbb R)\right)$ are transverse to the curves of $\boundedLocus(\Gauss(\alpha))$ made up by these stable manifolds. 

Again using the cone conditions, we then show that the associated (local) holonomy maps from the set $\gamma_\lambda(\mathbb R)\cap \boundedLocus(\Gauss(\alpha))$ to $T_{a_1}(\gamma_\lambda(\mathbb R))\cap \boundedLocus(\Gauss(\alpha))$ along the leaves of $\boundedLocus(\Gauss(\alpha))$, and vice versa, have $C^1$ extensions (see Figure~\ref{Figure: Heuristic Argument}). 

\begin{figure}[h]
   \centering
   \renewcommand\scriptsize{} 
   \begin{tikzpicture}[scale=5]

   \draw[black,->] (-0.4, -0.65) -- (0.4, -0.65);

   \coordinate[label=below: \scriptsize Holonomy] (C) at (0, -.65);


   \draw[blue, very thick] (-0.65 ,0.25) .. controls (0, 0.45) .. (0.65,0.4);

\draw[red] (-0.65 ,0.2) .. controls (0, 0.4) .. (0.65,0.35);

\draw[red] (-0.65 ,0.15) .. controls (0, 0.35) .. (0.65,0.3);

\draw[blue, very thick] (-0.65 ,0.1) .. controls (0, 0.3) .. (0.65,0.25);

\draw[red] (-0.65 ,0.05) .. controls (0, 0.25) .. (0.65,0.2);

\draw[red] (-0.65 ,0) .. controls (0, 0.2) .. (0.65,0.15);

   \draw[blue, very thick] (-0.65 ,-0.05) .. controls (0, 0.15) .. (0.65,0.1)node[right]{\scriptsize $\boundedLocus\left(\Gauss(\alpha)\right)$};

\draw[blue, very thick] (-0.65 ,-0.25) .. controls (0, -0.05) .. (0.65,-0.15);

\draw[red] (-0.65 ,-0.3) .. controls (0, -0.1) .. (0.65,-0.2);

\draw[red] (-0.65 ,-0.35) .. controls (0, -0.15) .. (0.65,-0.25);

\draw[blue, very thick] (-0.65 ,-0.4) .. controls (0, -0.2) .. (0.65,-0.3);


\draw[black, very thick] (-0.45,0.5) -- (-0.45,-0.5)node[below, left]{\scriptsize $\gamma_\lambda(\mathbb R)$};

\draw[black, very thick] (0.47, 0.52) .. controls (0.5, 0) .. (0.49, -0.52)node[below, right]{\scriptsize $T_{a_1}\left(\gamma_\lambda(\mathbb R)\right)$};


\end{tikzpicture}
    
    \caption{Illustration of the holonomy map $\gamma_{\lambda}(\mathbb R)\cap \boundedLocus(\Gauss(\alpha))\rightarrow T_{a_1}\left(\gamma_{\lambda}(\mathbb R)\right)\cap \boundedLocus(\Gauss(\alpha))$. The curves in blue represent the set $\boundedLocus(\Gauss(\alpha))$ and the red curves are part of an extended $C^1$ foliation.}
    \label{Figure: Heuristic Argument}

\end{figure}

In particular, we are able to deduce that the sets $\gamma_\lambda(\mathbb R)\cap \boundedLocus(\Gauss(\alpha))$ and $T_{a_1}\left(\gamma_\lambda(\mathbb R)\right)\cap \boundedLocus(\Gauss(\alpha))$ have the same Hausdorff dimension. Theorem~\ref{theorem spectra are diffeomorphic} now follows by noting that $\Sigma_{\lambda, \Gauss(\alpha)}$ is diffeomorphic to $\gamma_\lambda(\mathbb R)\cap \boundedLocus(\Gauss(\alpha))$ and $\Sigma_{\lambda,\alpha}$ is diffeomorphic to $T_{a_1}\left(\gamma_\lambda(\mathbb R)\right)\cap \boundedLocus(\Gauss(\alpha))$. We note that the global picture given in Figure~\ref{Figure: Heuristic Argument} is not the exact formal argument used, and rather, this technique of comparing dimensions via holonomy maps is done on a local scale, but we encourage the reader to keep this figure in mind as a heuristic approach throughout the formal argument given in Section~\ref{Section: Local Dimension} below. 

More precisely, Section~\ref{Section: Local Dimension} is dedicated to developing the stable manifold theory for non-stationary dynamics of any finite collection of trace maps, and showing that the local holonomy maps associated to the stable manifolds that make up $\boundedLocus(\alpha)$ are $C^1$, for any irrational $\alpha$ of bounded type. A key step in comparing the dimensions of the sets $\gamma_\lambda(\mathbb R)\cap \boundedLocus(\Gauss(\alpha))$ and $T_{a_1}\left(\gamma_\lambda(\mathbb R)\right)\cap \boundedLocus(\Gauss(\alpha))$ via local holonomy maps is to show that the stable manifold of any point in the intersection $\gamma_\lambda(\mathbb R)\cap \boundedLocus(\Gauss(\alpha))$ intersects the curve $T_{a_1}(\gamma_\lambda(\mathbb R))$, up to a finite group of symmetries, and vice versa. This technical step is handled in Section~\ref{s: existence of intersection of the stable manifolds}. The proofs of all the main theorems are then concluded in Section~\ref{Section: Concluding the Proofs}.

 For our arguments, we use several results concerning cone fields and stable manifold theory. The results we need are standard and written in the literature for single maps or stationary systems, but we provide analogous statements for families of maps to handle our non-stationary setting. The precise statements and arguments are given in Appendices~\ref{General Cone Field Theory} and~\ref{appendix section: Existence and Regularity of Non-stationary Stable Laminations}, and are referenced throughout the paper. 

\subsection{The Bounded-Type Assumption}\label{ss: The Bounded-Type Assumption and Future Directions}

Our bounded-type assumption is used to ensure the following condition: 
\begin{quote}
    The collection of trace maps $\{T_a : a=a_i\text{ for some }i\}$ is uniformly bounded in the $C^2$ topology (over compact sets).
\end{quote}
This boundedness assumption is required to ensure that the (local) holonomy maps associated to $\boundedLocus(\Gauss(\alpha))$ have $C^1$ extensions. For instance, in~\cite{Lu2026}, an example is given of a non-stationary system of Anosov diffeomorphisms of the two-torus given by a collection of maps without uniformly bounded $C^2$ norms, and for which there is a non-stationary stable holonomy whose derivative blows up. 

While the set of bounded-type irrationals is a Lebesgue measure zero set, it has full Hausdorff dimension and is dense in $[0,1]$. We conjecture that the above argument of comparing dimensions via holonomy maps can be met for Lebesgue-almost every irrational $\alpha$, which would resolve Bellissard's Conjecture in full. For instance, in this work, we show that
the collection of curves $\boundedLocus(\alpha)$ can be (locally) extended to a $C^1$ foliation by showing their tangent directions can be included into a $C^1$ direction field. However, it would be enough to show the weaker statement that the holonomies are bi-Lipschitz, or even bi-H\"older with exponent arbitrarily close to $1$. This offers a different approach of working with the holonomies directly, but we believe that these methods will rely on the specific dynamical properties of the trace maps, rather than a general theory.

\subsection{Future Directions}\label{ss: Future Directions}

The question of smoothness of stable holonomy maps has been addressed in many stationary contexts for uniformly and partially hyperbolic systems~\cite{HP1970, H1994, H1997, PSW1997, PR2002}, and as a dynamical tool, has applications in smooth ergodic theory~\cite{A1967,H1971}, rigidity theory~\cite{HK1990, G2001}, and dimension theory~\cite{PV1988}, but to the best of our knowledge, has not been investigated nearly as much in the non-stationary or random dynamical setting, and only in a few special cases \cite{S2011, ZLZ2023}.

In terms of the dimension of transitive hyperbolic attractors, the smoothness of the stable holonomies guarantees that the local stable dimension of such an attractor coincides with its global dimension~\cite{PV1988}. This is a helpful tool in developing the thermodynamic formalism in order to analyze the dimension of such invariant sets~\cite{MM1983} through the so-called \emph{Bowen's Formula}, which relates the topological pressure of the hyperbolic transformation to the dimension of its invariant set. The key point is that it allows one to restrict one's attention to the dynamics of the system on small scales. We refer the reader to~\cite{B2012} for a formal presentation of thermodynamic formalism and its relation to dimension theory of hyperbolic invariant sets, in which the result of Palis and Viana~\cite{PV1988} is used in the deduction of Bowen's formula (see~\cite[Theorem 9.2]{B2012}), although this was not the original approach used by McCluskey and Manning~\cite{MM1983}.

For the trace maps, this thermodynamic formalism has been used to analyze various dynamical properties of the Fibonacci trace map (i.e., $T_1)$, and address several questions concerning the spectral properties of the Fibonacci Hamiltonian (i.e., $H_{\lambda,\frac{1}{\phi}, \omega}$, where $\phi=\frac{1+\sqrt{5}}{2}$ so that $\frac1{\phi}=[1,1,\dots]$).  The main works using this theory are due to D. Damanik, A. Gorodetski, and W. Yessen~\cite{DGY2016}, where they prove a strict inequality comparison between the optimal H\"older exponent of the integrated density of states, dimension of the density of states measure, dimension of the spectrum, and the upper transport exponent, of the Fibonacci Hamiltonian, and by M. Pollicott~\cite{P2015} where it is proved that the dimension of the spectrum and the dimension of the density of states measure, of the Fibonacci Hamiltonian, both vary analytically in $\lambda$.  

The dynamical progressions made here and in \cite{GJK} serve as a first step towards implementing these methods in the non-stationary regime, where we anticipate further novel insights to emerge.

\subsection*{Acknowledgments}

We thank Anton Gorodetski and Victor Kleptsyn for many helpful mathematical discussions. S. J. was supported by European Research Council (ERC GOAT 101053021, PI: S. Cantat). A. L. was partially supported by NSF grant DMS-2247966 (PI: A. Gorodetski).

\subsection*{Technology Statement}

The authors disclose the use of LLM-based AI tools ChatGPT (GPT-6, OpenAI) and Claude (Sonnet~5.5, Anthropic) for auditing, grammatical corrections, and literature search purposes. 

Within the auditing process, ChatGPT version GPT-6 was used to assist in correcting a technical error in an initial version of Proposition~\ref{prop: tangent set in center plane field - model}. However, we emphasize that the main ideas are pulled from~\cite[\S{3.3}]{BC2015}, and are merely adapted to our non-stationary context. The final arguments were written in full by the authors.

Figure~\ref{fig:bounded-locus-cbrt2} is generated by \texttt{Python 3.8}. All other figures were produced by the authors via TikZ.

Outside of these usages, the development of the content is fully due to the authors, and they take full responsibility for the correctness of the statements in this paper. 

\section{Preliminaries}\label{Preliminaries}

This section is dedicated to preliminary results concerning the dynamics of the so-called trace maps, and their relation to the spectra of interest. In particular, we introduce the maps formally and discuss their simultaneous hyperbolic behavior through cone conditions. 

\subsection{Trace Maps, Markov Surfaces, Bounded Loci}\label{ss: Trace Maps, Markov Surfaces, Bounded loci}

We first start by establishing some definitions and notation for the \emph{trace maps}, the corresponding invariant \emph{Markov surfaces}, and the non-stationary \emph{bounded locus} over a sequence of trace maps. The key connection here will be that the spectrum of a Sturmian Hamiltonian is encoded by the intersection of such a bounded locus with the \emph{lines of initial conditions}.

\subsubsection{Trace Maps}

Consider the renormalization map $\mathbf{T}:(0,1)\times \mathbb R^3\rightarrow (0,1)\times \mathbb R^3$ via
\begin{equation}\label{renormalization map equation}
    \mathbf{T}(\alpha; x,y,z):=\begin{cases}(\alpha/(1-\alpha); z,y,yz-x) & (\alpha<\frac12), \\ (2-(1/\alpha); x,z,xz-y) & (\alpha\geq\frac12), \end{cases}
\end{equation}
where the transformations on the $\mathbb R^3$ side are governed by the maps
\begin{align}
    F_x(x,y,z) &:= (x,z,xz-y), & F_y(x,y,z) &:= (z,y,yz-x).
\end{align}
The motivation of these maps can be found in~\cite[Appendix~A]{GJK}.

These maps can be studied further by some auxiliary functions. For instance, by the coordinate permutation $\sigma_{xy}(x,y,z):=(y,x,z)$, we have $F_x=\sigma_{xy}\circ F_y\circ\sigma_{xy}$. We also define
\begin{align}
    \tau_1(x,y,z) &:= (x,-y,-z), \label{e: sign-change 1} \\
    \tau_2(x,y,z) &:= (-x,y,-z), \label{e: sign-change 2}
\end{align}
and $\tau_3=\tau_1\circ\tau_2$. The trace maps $F_x$, $F_y$, the permutation $\sigma_{xy}$, and sign-change maps $\tau_i$ generate a group called the \emph{automorphism group of Markov surfaces}; we refer the reader to~\cite[\S\S{2.2--4}]{Cantat2009} for an introduction to the group. Here, we only pay attention to some sub-semigroups of it:
\begin{itemize}
    \item the semigroup $\langle F_x,F_y\rangle^+$ generated by $F_x$ and $F_y$, and
    \item the (semi)group $\mathfrak{T}=\{\mathrm{id},\tau_1,\tau_2,\tau_3\}$, called the \emph{sign-change group}.
\end{itemize}
Here, $\mathfrak{T}$ is a normal subgroup of the automorphism group, so that 
we have that for any $\tau\in\mathfrak{T}$ and $F\in\{F_x,F_y,\sigma_{xy}\}$, there is $\tau'\in\mathfrak{T}$ such that $F\circ\tau=\tau'\circ F$.

Iterating $\mathbf{T}$ over $\alpha=[a_1,a_2,\ldots]$ yields the following: For an even integer $k$, we have
\[\mathbf{T}^{a_1+\cdots+a_k}\left(\alpha;F_y(x,y,z)\right)=\left(\Gauss^k(\alpha);F_y\left( F_x^{a_k}\circ F_y^{a_{k-1}}\circ \cdots\circ F_x^{a_2}\circ F_y^{a_1}(x,y,z)\right)\right).\]
(See Equation~(A.5) of \cite{GJK}.) 
But since the string $F_x^{a_k}\circ F_y^{a_{k-1}}\circ \cdots\circ F_x^{a_2}\circ F_y^{a_1}$ can be decomposed as
\[\sigma_{xy}\circ F_y^{a_k}\circ \sigma_{xy}\circ F_y^{a_{k-1}}\circ \cdots\circ \sigma_{xy}\circ F_y^{a_2}\circ\sigma_{xy}\circ F_y^{a_1},\]
we see that the `unit' action for this iteration is determined by the maps $\sigma_{xy}\circ F_y^{a_i}$, which motivates the following definition. 
For $a\in\mathbb N$, define the $a^{\text{\emph{th}}}$ \emph{trace map} $T_a:\mathbb R^3\rightarrow \mathbb R^3$ as 
\begin{equation}
    T_a:=\sigma_{xy}\circ F_y^a.
\end{equation}
A computation gives 
\begin{equation}\label{trace map equation} 
    T_a(x,y,z)=\begin{pmatrix} y \\ \begin{pmatrix} 0 & 1 \\ -1 & y \end{pmatrix}^a\begin{pmatrix} x \\ z \end{pmatrix}\end{pmatrix}=\begin{pmatrix} y \\ -U_{a-2}(\frac{y}2)x+U_{a-1}(\frac{y}2)z \\ -U_{a-1}(\frac{y}2)x+U_a(\frac{y}2)z \end{pmatrix},
\end{equation}
where $U_a(t)$ is the degree $a$ Chebyshev polynomial of the second kind. That is,
\begin{equation}
    U_a(\cos\theta)=\frac{\sin((a+1)\theta)}{\sin\theta},
\end{equation}
for any $\theta\in\mathbb{C}$. This family of polynomials satisfies the recurrence relation 
\begin{align}
    U_n\left(\frac{y}2\right) &= yU_{n-1}\left(\frac{y}2\right)-U_{n-2}\left(\frac{y}2\right), &
    U_{-1}\left(\frac{y}2\right) &= 0, &
    U_0\left(\frac{y}2\right) &= 1,
\end{align}
for each $n\geq 1$.

Although we will denote compositions of functions by $f_1\circ\cdots\circ f_n$ formally, as in theorem statements, we may abbreviate it as $f_1\cdots f_n$ when no confusion is expected. 
Moreover, for a family of diffeomorphisms $\mathcal{F}$, we define its \emph{power} $\mathcal{F}^n$, $n\in\mathbb Z\setminus\{0\}$, as
\begin{equation}
    \mathcal{F}^n := \begin{cases}
        \{f_1\circ\cdots\circ f_n : f_i\in\mathcal{F}\} & (n\geq 1), \\
        \{f_1^{-1}\circ\cdots\circ f_{|n|}^{-1} : f_i\in\mathcal{F}\} & (n\leq -1).
    \end{cases}
\end{equation}
For a subset $\mathcal{A}\subset\mathbb N$ of natural numbers, define
\begin{equation}
    \mathcal T_{\mathcal A}:=\{T_a : a\in\mathcal{A}\}.
\end{equation}

\subsubsection{Markov Surfaces}

The maps $F_x$, $F_y$, $\sigma_{xy}$, (and hence the maps $T_a$) and the sign-change group $\mathfrak{T}$ preserve the \emph{Fricke--Vogt invariant}. Namely, for 
\begin{equation}
    P(x,y,z)=x^2+y^2+z^2-xyz-4,
\end{equation}
and any $F\in\{F_x,F_y,\sigma_{xy}\}\cup\{T_a : a\in\mathbb N\}\cup\mathfrak{T}$, we have
\begin{equation}
    P\left(F(x,y,z)\right)=P(x,y,z).
\end{equation}
The level set of this invariant is called the \emph{Markov surface}. We denote it by $S_{\lambda}\subset \mathbb R^3$, which is defined as the surface
\begin{equation}\label{Markov surface equation}
    S_{\lambda}:=\left\{(x,y,z)\in\mathbb R^3 : P(x,y,z)=\lambda^2\right\}.
\end{equation}
The choice of $\lambda^2$ is related to our choice of so-called \emph{lines of initial conditions} $\gamma_\lambda$ and $\gamma_\lambda'$ (see \eqref{the initial curve} below). Note that $P$ evaluated at $\gamma_\lambda(E)$ and $\gamma_\lambda'(E)$ equals $\lambda^2$. 

A key subset, called the \emph{recurrence region}, is defined as
\begin{equation}
\label{recurrence region}
    \recurRegion := \{(x,y,z)\in S_\lambda : |x|\leq 2\text{ or }|y|\leq 2\}.
\end{equation}
Its importance in our study will be revealed in Theorem~\ref{theorem relating spectrum to bounded orbit set} below.

We equip this surface with the Riemannian metric given by 
\begin{equation}
\label{eqn:riemannian-metric}
g = \frac{(dx)^2+(dy)^2+(dz)^2}{\sqrt{(P_1)^2+(P_2)^2+(P_3)^2}},
\end{equation}
where $P_1=2x-yz$, $P_2=2y-xz$, and $P_3=2z-xy$ are derivatives of the Fricke--Vogt invariant, in variables $x$, $y$, and $z$ respectively. The surface $S_\lambda$ is smooth if $\lambda>0$, so these derivatives do not vanish all at once. This choice of metric has the volume form
\begin{equation}
\label{eqn:symplectic-form}
\Omega=\frac{dx\wedge dy}{P_3}=\frac{dy\wedge dz}{P_1}=\frac{dz\wedge dx}{P_2},
\end{equation}
which is invariant under the maps $F_x$, $F_y$, and the group $\mathfrak{T}$, while it changes sign under $\sigma_{xy}$. That is, we have $F_x^\ast\Omega=F_y^\ast\Omega=\Omega$, yet $\sigma_{xy}^\ast\Omega=-\Omega$.

\subsubsection{Bounded Loci}

\begin{figure}
    \centering
    \includegraphics[width=0.75\linewidth]{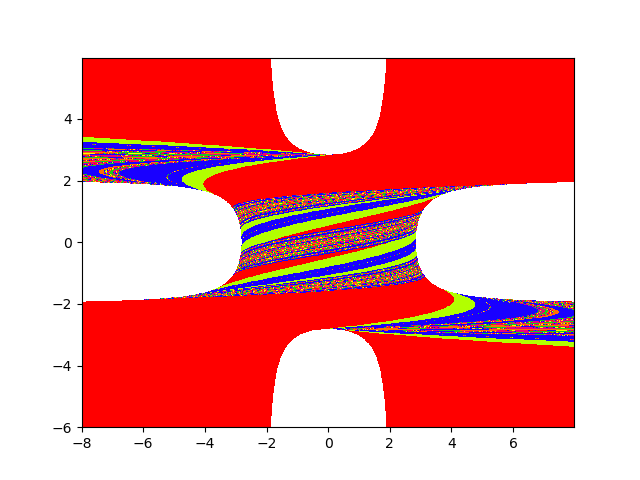}
    \caption{The bounded locus $\boundedLocus(\alpha)$ with $\alpha=\sqrt[3]{2}-1=[3,1,5,1,\ldots]$ and $\lambda=2$, sketched on the chart $\{P_3=2z-xy>0\}\subset S_\lambda$ that has the coordinates $(x,y)$. The color indicates the least $n$ such that $T_{a_n}\circ\cdots\circ T_{a_1}(p)\in F_y^{-1}(\outerSpace)$ (see Lemma~\ref{outer space}).}
    \label{fig:bounded-locus-cbrt2}
\end{figure}

For an irrational $\alpha=[a_1,a_2,\dots]\in(0,1)$, consider the \emph{bounded locus}
\begin{equation}
    \label{the bounded locus}
    \boundedLocus(\alpha):=\left\{p\in S_{\lambda} : \left(T_{a_n}\circ\cdots\circ T_{a_1}(p) \right) \ \text{is a bounded sequence} \right\}.
\end{equation}
(See Figure~\ref{fig:bounded-locus-cbrt2} for a sketch.) This locus is invariant under the sign-change group $\mathfrak{T}$. 

Consider the parametrized lines $\gamma_{\lambda},\gamma_{\lambda}':\mathbb R\rightarrow S_\lambda$ defined as
\begin{align}
    \label{the initial curve}
    \gamma_{\lambda}(E)&:=(2,E,E-\lambda), &
    \gamma_\lambda'(E)&:=(2,E,E+\lambda).
\end{align}
Observe that $\gamma_\lambda'(-E)=\tau_1\circ\gamma_\lambda(E)$, with $\tau_1\in\mathfrak{T}$~\eqref{e: sign-change 1}. 
Then, we know (see also~\cite[Theorem~10.5.2]{DF2024} and \cite[Proposition~1.1]{GJK}):

\begin{theorem}[\cite{BIST1989,D2000}]
\label{theorem relating spectrum to bounded orbit set}
    Let $\lambda>0$ and $\alpha\in(0,1)$ be irrational with the continued fraction expansion $\alpha=[a_1,a_2,\ldots]$. Then $\boundedLocus(\alpha)$ coincides with the set of points $p\in S_\lambda$ whose trajectory $(T_{a_n}\circ\cdots\circ T_{a_1}(p))_{n=0}^\infty$ eventually enters $\recurRegion$ and stays there forever. That is,
    \[\boundedLocus(\alpha) = \bigcup_{n=0}^\infty\bigcap_{j=n}^\infty (T_{a_j}\circ\cdots\circ T_{a_1})^{-1}(\recurRegion).\]
    Moreover, $E\in \Sigma_{\lambda, \alpha}$ if and only if $\gamma_{\lambda}(E)\in \boundedLocus(\alpha)$ if and only if $\gamma_\lambda'(-E)\in\boundedLocus(\alpha)$.
\end{theorem}

That is, the intersection of $\boundedLocus(\alpha)$ with the level set $\{x=2\}\subset S_\lambda$ encodes what the spectrum $\Sigma_{\lambda,\alpha}$ is. 
Because of this relation, we call the lines 
\begin{equation}
    \INITIALLINE:=\gamma_\lambda(\mathbb R)\sqcup\gamma_\lambda'(\mathbb R)
\end{equation}
the \emph{lines of initial conditions}.

So na\"ively speaking, we may guess that $\Sigma_{\lambda,\alpha}$ and $\Sigma_{\lambda,\Gauss(\alpha)}$ are equidimensional once we know that $\boundedLocus(\alpha)$ exhibits a foliation structure, as we will formally verify in Section~\ref{Section: Concluding the Proofs}.

It is known that 

\begin{theorem}[{\cite[Theorem~1.2]{Cantat2009}}]\label{theorem: Cantat}
    For each $a\in\mathbb N$ and $\lambda>0$, the two-sided bounded locus
\begin{equation}
   \mathcal B_{a,\lambda}:=\left\{p\in S_\lambda : \left(T_a^n(p)\right)_{n\in\mathbb Z} \ \text{is bounded}\right\}
\end{equation}
is a locally maximal hyperbolic set for $T_a\restriction_{S_\lambda}$, and is homeomorphic to a Cantor set.
\end{theorem}

So, when $\alpha=[a,a,\ldots]$ is a metallic mean, the set $\gamma_{\lambda}(\mathbb R )\cap \boundedLocus(\alpha)$ is precisely the intersection of the stable lamination of $\mathcal B_{a,\lambda}$ with $\gamma_\lambda(\mathbb R)$. We are interested in reproducing the same picture for bounded-type frequencies, so we must consider the simultaneous hyperbolic behavior of the family of maps $\{T_a : a\in\mathcal{A}\}$, where $\mathcal A \subset \mathbb N$ is finite, when restricted to each surface $S_\lambda$, instead of a single map $T_a$. 

It was shown in~\cite{GJK} that there is a cone field which is invariant for each trace map simultaneously, and as we will see, any finite collection of trace maps will then satisfy a so-called \emph{common cone condition} over a given region of $S_\lambda$. 

\subsection{Cone Fields}\label{ss:Cone Field Definition Subsection}

In this subsection, we formally describe the notions of cones and cone conditions needed to formally describe simultaneous hyperbolic behavior for families of maps. Let $M$ be a smooth $k$-dimensional Riemannian manifold. 
\begin{definition}
For $x\in M$, a set $C(x)\subset T_xM$ is a $d$\emph{-dimensional cone} if $C(x)$ is closed under multiplication by $\mathbb{R}_{>0}=(0,\infty)$ and
    \begin{itemize}
        \item $C(x)=\overline{\text{int}(C(x))}$,
        \item $\text{int}\left(C(x)\right) \cup\{0\}$ contains a $d$-dimensional subspace of $T_xM$, and
        \item $ \left(T_xM\setminus C(x)\right)\cup \{0\}$ contains a $(k-d)$-dimensional subspace of $T_xM$.
    \end{itemize}
    We also define the \emph{complementary cone of} $C(x)$ to be
    \begin{equation}
      C^*(x):=\overline{T_xM\setminus C(x)}
    \end{equation}
    which is a $(k-d)$-dimensional cone. 
\end{definition}

\begin{remark}
For our purposes, we will work with $d$-dimensional cone fields that have an adapted metric $|{}\cdot{}|$ on $TM$ and a splitting (measurable or continuous) $TM=E_1\oplus E_2$ with $\mathrm{rank}(E_2)=d$, so that it can be written as
    $$C=\{(v_1,v_2)\in E_1\oplus E_2 : |v_1|\leq \gamma |v_2|\},$$
    for some $\gamma>0$.
    If we design the adapted metric to be an inner product norm, this formulation may be understood as that $C$ is defined as the nonnegative locus of the quadratic form
    \[Q(v_1+v_2) = |v_2|^2-\gamma^{-2}|v_1|^2.\]
\end{remark}

\begin{definition}
For a set $U\subset M$, we call a collection of $d$-dimensional cones $C=\bigsqcup_{x\in U}C(x)\subset T_UM$, $C(x)\subset T_xM$, a $d$\emph{-dimensional cone field over} $U$. The \emph{complementary cone field} of $C$ is defined to be $C^*:=\bigsqcup_{x\in U}C^*(x)$. We say that $C$ is a \emph{continuous cone field} over $U$ if the set of unit vectors of $C(x)$, and $ T_xM\setminus\mathrm{int}(C(x))$, vary continuously in $x$ in the Hausdorff topology.
\end{definition}

\begin{definition}[Pushforward Cone Fields]
    Let $f\colon U\to V$ be a diffeomorphism and suppose $C=\bigsqcup_{x\in U}C(x)$ is a cone field. The \emph{pushforward} cone field is the cone field $(f_\ast C)=\bigsqcup_{y\in V}(f_\ast C)(y)$ on $V=f(U)$ given by
    \begin{equation}
        (f_\ast C)(y) := D_{f^{-1}(y)}f(C\left(f^{-1}(y)\right)).
    \end{equation}
\end{definition}
\begin{remark}
    We distinguish the following two uses of the pushforward notation: if we denote $Df\colon TU\to TV$ by $f_\ast$, then $(f_\ast C)(x)\neq f_\ast(C(x))$: the left hand side is based at $x$, while the right hand side is based at $f(x)$. We strongly prefer $(f_\ast C)(x)$ in this work, but we remark this to clarify potential confusions.
\end{remark}

Notice that if $C$ is a continuous cone field, then its complementary cone field is also continuous. 

\begin{definition}
 Let $U\subset M$ and $C=\bigsqcup_{x\in U}C(x)$ be a $d$-dimensional cone field over $U$. We say that a collection of mappings $\mathcal F \subset \mathrm{Diff}^1\left(M\right)$
 \begin{itemize}
     \item \emph{contracts} the cone field $C$ if for all $f\in \mathcal F$, if $x\in U\cap f(U)$, then 
 $$
 (f_\ast C)(x)\subset\mathrm{int}(C(x)).$$
 \item \emph{eventually contracts} the cone field $C$ if there is an $n_0\in\mathbb N$ such that for any $n\geq n_0$, and any $n$-many maps $f_1,\dots,f_n\in \mathcal F$, if $x\in U\cap \bigcap_{i=1}^n (f_{1}\circ\cdots \circ f_i)(U) $, then 

 \begin{equation}
 \label{eqn:eventual-contraction}
     ((f_1\circ\cdots\circ f_n)_\ast C)(x)\subset\mathrm{int}(C(x)).
 \end{equation}

\item \emph{eventually uniformly contracts $C$} if there exists $\beta>0$ and $n_0\in\mathbb N$ such that for every $n\geq n_0$, and any $n$-many maps $f_1,\dots,f_n\in \mathcal F$, if $x\in U\cap \bigcap_{i=1}^n (f_{1}\circ\cdots \circ f_i)(U)$, then \eqref{eqn:eventual-contraction} holds,  and
\begin{equation}
    \angle(v,w)\geq\beta,
\end{equation}
for any nonzero $v\in\partial C$ and $w\in (f_1\circ\cdots\circ f_n)_\ast C$. 

\item \emph{expands vectors of} $C$, if it eventually contracts $C$, and there is some $c>0$ and $\mu>1$ such that 
$$\left\|D(f_1\circ\cdots\circ f_n) v\right\|\geq c\mu^n\|v\|$$

    for any maps $f_1,\dots, f_n \in \mathcal F$, $x\in U\cap \left(\bigcap _{i=1}^n(f_1\circ\dots\circ f_i)(U)\right)$
    and vector $v\in C \left(f_n^{-1}\circ\cdots\circ f_1^{-1}(x)\right)$.

    \item satisfies a \emph{common cone condition} with respect to $C$ if $\mathcal F^{-1}$ eventually uniformly contracts $C$ and expands vectors from it, and $\mathcal F$ does the same to the complementary cone field $C^*$.
 \end{itemize}
\end{definition}

\begin{remark}
    Notice that in the definition of a common cone condition, we require that $\mathcal F^{-1}$ contracts $C$, rather than $\mathcal F$, so that $C$ acts as a ``stable'' cone field for the family of maps $\mathcal F$. Also, notice that when $\mathcal F$ is a family of finitely many (or even $C^1$-compact set of) diffeomorphisms, eventual uniform contraction of $C$ by $\mathcal F^{-1}$ implies eventual uniform contraction of $C^*$ by $\mathcal F$.
\end{remark}

\begin{remark}\label{appendix remark on uniform contraction of cones for finite set}
If $U\subset M$ is compact, $\mathcal F$ is finite, and $C$ is a continuous cone field, it follows that $\mathcal F$ eventually uniformly contracts the cone field $C$ if $\mathcal F$ eventually contracts $C$. In addition, if $M$ is a surface and $\mathcal F$ is a collection of volume-preserving diffeomorphisms, $\mathcal{F}$ expands vectors of a cone field when it shrinks $C$ by a small angle (see Lemma~\ref{uniformly expanding: preliminary} in the appendix for a precise statement).
\end{remark}

\begin{remark}
    In the classical instance of uniform hyperbolicity, a diffeomorphism $f:M\rightarrow M$ is uniformly hyperbolic over an invariant set $\Lambda$ if and only if $\{f\}$ satisfies a (common) cone condition over some cone field $C$ defined over $\Lambda$. 
\end{remark}

We refer the reader to Appendix~\ref{General Cone Field Theory} for general results concerning the theory of cone fields. Many of the listed results, which are standard or extend easily to the non-stationary setting, will be used in the subsequent proofs.

\subsection{Invariant Cone Field of the Trace Maps}\label{ss: Invariant Cone Field of the Trace Maps}

We recall the following \emph{recurrence region} of the surface $S_\lambda$:
\begin{equation}
    \tag{\ref{recurrence region}}
    \recurRegion:=\left\{(x,y,z)\in S_{\lambda} : |x|\leq 2 \ \text{or} \ |y|\leq 2\right\}.
\end{equation}
It is the union of two subregions
\begin{align}
    \recurRegion^x &:= \left\{(x,y,z)\in S_{\lambda} : |x|\leq 2\right\}, \label{recurrence region x} \\
    \recurRegion^y &:= \left\{(x,y,z)\in S_{\lambda} : |y|\leq 2\right\}, \label{recurrence region y}
\end{align}
which we call the \emph{$x$-small} and \emph{$y$-small} regions, respectively.

Let $U\subset S_\lambda$ be open. To establish some terms and notations, following~\cite[\S{3}]{GJK}, we introduce a method to describe a 1-dimensional cone field $C$ on $U$. Namely, it will be the nonnegative locus of a field $Q=(Q_p)_{p\in U}$ of indefinite quadratic forms, so that for each $p\in U$,
\[C(p) = \{v\in T_pU : Q_p(v)\geq 0\}.\]
Any such $Q$ can locally be decomposed as $Q=\omega\cdot\omega'$, using two 1-forms $\omega$ and $\omega'$. We call the (local) foliations $\omega=0$ and $\omega'=0$ the \emph{boundaries} of the cone field $C=\{Q\geq 0\}$.

We list some essential points of the stable cone field found in~\cite[Appendix~B]{GJK} as follows.

\begin{theorem}\label{main invariant cones}
    Let $\lambda>0$. There is a one-dimensional continuous cone field $\stableCone=\bigsqcup_{p\in \mathcal{N}}\stableCone(p)$ on a neighborhood $\mathcal{N}$ of $\recurRegion$ with the following properties.
    \begin{enumerate}[(a)]
        \item For any $a\in\mathbb N$, if $p\in\recurRegion\cap T_a^{-1}(\recurRegion)$,
        \[\left((T_a^{-1})_\ast\stableCone\right)(p)\subset\stableCone(p).\]
        \item Moreover, $\stableCone$ is contracted by $\left\{(T_a\circ T_b)^{-1} : a,b\in\mathbb N\right\}$.
        \item The restriction of $\stableCone$ on the $x$-small region $\recurRegion^x$ has a boundary $dx=0$.
        \item The restriction of $\stableCone$ on the $y$-small region $\recurRegion^y$ has a boundary $dy=0$.
        \item The restriction of $\stableCone$ on the intersection $\recurRegion^x\cap\recurRegion^y$ is given as
        \[\stableCone\restriction_{\recurRegion^x\cap\recurRegion^y}=\left\{\frac{dx\cdot dy}{P_3}\geq 0\right\}=\begin{cases} \{dx\cdot dy\geq 0\} & \text{when }P_3>0, \\ \{dx\cdot dy\leq 0\} & \text{when }P_3<0 \end{cases}.\]
        \item The restriction of $\stableCone$ on the region
        \[\Delta_y=\{(x,y,z)\in S_\lambda : |x|\leq 2,|y|>2,|z|\leq 2\}\]
        is given as
        \[\stableCone\restriction_{\Delta_y}=\left\{{dx\cdot(dx-\mathsf{sgn}(y)\,dz)}\ge0\right\}.\]
    \end{enumerate}
\end{theorem}

To understand the significance of the quantity $P_3=2z-xy$ in these expressions, consult~\cite[Appendix~C.3]{GJK}.

\subsection{Special Subsets of Markov Surfaces}

To understand the dynamical behavior of the trace maps $T_a$, we will introduce some special subsets of the Markov surface $S_\lambda$. One class of subsets is a partition of the recurrence region into regions where the maps $F_x$ and $F_y$ each exhibit special behavior. We also record some regions where points are guaranteed to have orbits that diverge to infinity.

\subsubsection{A Partition of the Recurrence Region}\label{ss: partition of the recurrence region}

In~\cite[\S{2}]{GJK}, a partition of the recurrence region $\recurRegion$ is introduced to study the behavior of the maps $F_x(x,y,z)=(x,z,xz-y)$ and $F_y(x,y,z)=(z,y,yz-x)$. We recall the notation $\Delta_y$ from Theorem~\ref{main invariant cones} and extend it as follows.
\begin{itemize}
	\item Given a subset $Y$ of $\{x,y,z\}$, we let $\Delta_Y$ be the points $(x,y,z)\in S_\lambda$ such that
    \begin{enumerate}[(i)]
        \item The variables in $Y$ are large (absolute value $>2$)
        \item The variables \emph{not} in $Y$ are small (absolute value $\le 2$)
    \end{enumerate}
For instance, we have
\begin{align*}
	\Delta_y &=\{(x,y,z)\in S_\lambda : |x|\le 2,|y|>2,|z|\le 2\}; \\
	\Delta_{xz} &=\{(x,y,z)\in S_\lambda : |x|>2,|y|\le 2,|z|>2\}.
\end{align*}
	We decorate this notation by some signs to indicate the signs of large variables. For instance, we have
	\[\Delta_{xz}^{++}=\{(x,y,z)\in S_\lambda : x>2,|y|\le 2,z>2\}.\]
	\item Recall the region
    \begin{align*}
        \Delta_0&=\{(x,y,z)\in S_\lambda : |x|\le 2,|y|\le 2\} \\
        &=\recurRegion^x\cap\recurRegion^y=\Delta_\emptyset\cup\Delta_z,
    \end{align*}
	which turns out to be handy in analyzing the stable cone field. We also decorate it by the signs $\pm$, but in a less canonical way:
\begin{align*}
	\Delta_0^+ &=\{(x,y,z)\in\Delta_0 : P_3>0\}, \\
	\Delta_0^- &=\{(x,y,z)\in\Delta_0 : P_3<0\},
\end{align*}
    where we recall that $P_3=2z-xy$, together with $P_1=2x-yz$ and $P_2=2y-xz$.
\end{itemize}

The regions $\Delta_0$, $\Delta_y$, and $\Delta_x$ are bounded (and are the only bounded ones); this can be quantitatively stated as the following.

\begin{lemma}
\label{lem:size-bound-of-compact-pieces}
    Let $\|{}\cdot{}\|$ be the max norm on $\mathbb R^3$. For any $p\in\Delta_0\cup\Delta_y\cup\Delta_x$, we have $\|p\|\le 2+\lambda$.
\end{lemma}
\begin{proof}
    By the coordinate symmetry, it suffices to show this for $p\in\Delta_0$. Write $p=(x,y,z)$. In that case, as we have $\max(|x|,|y|)\le 2$, it suffices to show $|z|\le 2+\lambda$. Since $z$ is a zero of the polynomial
    \[Q(Z)=Z^2-xyZ+x^2+y^2-4-\lambda^2,\]
    it suffices to show that $Q(2+\lambda)\ge 0$ and $Q(-2-\lambda)\ge 0$. 
    Let
    \begin{align*}
        N &=\min\left\{Q(2+\lambda),Q(-2-\lambda)\right\} \\
        &=(2+\lambda)^2-(2+\lambda)|xy|+x^2+y^2-4-\lambda^2.
    \end{align*}
    We aim to show $N\ge 0$. By the Cauchy--Schwarz inequality we have $x^2+y^2\ge 2|xy|$, so
    \begin{align*}
        N&\ge (2+\lambda)^2-(2+\lambda)|xy|+2|xy|-4-\lambda^2 \\
        &= 4\lambda-\lambda|xy|=\lambda(4-|xy|)\ge 0,
    \end{align*}
    given that $|x|,|y|\le 2$.
\end{proof}

\subsubsection{The Outer Space: A Region Disjoint from the Bounded Loci}

Recall, in~\cite[\S{2.3}]{GJK}, the definition of the \emph{outer space}
\begin{equation}
    \label{outer space definition}
    \outerSpace:=\{(x,y,z)\in S_\lambda : |z|>\max(|x|,|y|); \ \min(|x|,|y|)\geq 2\},
\end{equation}
which is a subset of $S_\lambda$ that is invariant under the maps $F_x$, $F_y$, and $\sigma_{xy}$. 
This subset satisfies the following dynamical properties, as formally stated and proven in~\cite[\S{2.3}]{GJK}.
\begin{enumerate}[(1)]
    \item The trace map iteration of any point in the outer space diverges to infinity.
    \item For any point in the surface $S_\lambda$, if its trace map trajectory diverges to infinity, then the trajectory eventually stays completely in the outer space.
\end{enumerate}

It follows readily that the outer space $\outerSpace$ is disjoint from the bounded locus $\boundedLocus(\alpha)$, for any irrational angle $\alpha$. We remark one further fact below.
\begin{lemma}
    \label{outer space}
    For any irrational angle $\alpha$, the preimage $F_y^{-1}(\outerSpace)$ is disjoint from $\boundedLocus(\alpha)$.
\end{lemma}
\begin{proof}
    Write $\alpha=[a_1,a_2,\dots]$. Suppose $\bldx\in F_y^{-1}(\outerSpace)$, so that $F_y(\bldx)\in\outerSpace$. By the $F_y$- and $\sigma_{xy}$-invariance of $\outerSpace$, we infer that $T_{a_1}(\bldx)\in\outerSpace$. The trace map iteration of this point, $(T_{a_n}\circ\cdots\circ T_{a_2}(T_{a_1}(\bldx)))_{n=2}^\infty$, must diverge to infinity so that $\bldx\notin\boundedLocus(\alpha)$.
\end{proof}

A remarkable consequence is that a certain partition element of $\recurRegion$ avoids the bounded locus.

\begin{lemma}
\label{lem:avoided-region-yz}
    We have $\overline{\Delta_{yz}}\subset F_y^{-1}(\outerSpace)$. In particular,  $\overline{\Delta_{yz}}\cap\boundedLocus(\alpha)=\emptyset$.
\end{lemma}
\begin{proof}
    Let $p=(x,y,z)\in S_\lambda$ be with $|x|\le 2$, $|y|\ge 2$, and $|z|\ge 2$. Let $(x',y',z')=F_y(p)$. Then we have $|x'|=|z|\ge 2$, $|y'|=|y|\ge 2$, so that
    \[|z'|=|yz-x|\ge |yz|-|x|\ge 2|y|-2\ge |y|=|y'|,\]
    and likewise $|z'|\ge|z|=|x'|$.
    
    If we have $|z'|=|y'|$, then we must have $|y|=2=|z'|$. Up to a sign-change map, we may assume that $y=2$ and $z\ge 2$. From $y=2$ we have $(x-z)^2=\lambda^2$, and from $z\ge 2\ge x$ we have $x=z-\lambda$, and $z'=yz-x=z+\lambda>2$ follows, which is a contradiction. A similar argument applies when $|z'|=|x'|$, with the roles of $y$ and $z$ interchanged.

    This concludes $|z'|>|x'|$ and $|z'|>|y'|$, proving that $F_y(p)\in\outerSpace$.
\end{proof}

\section{Neighborhood of Bounded Orbits}\label{Neighborhoods of Bounded Orbits}

Although the bounded locus~$\boundedLocus(\alpha)$~\eqref{the bounded locus} is characterized by the points $p\in S_\lambda$ such that the iterated trace map images $T_{a_n}\circ\cdots\circ T_{a_1}(p)$ stay bounded, the bound depends on $p$. However, it turns out that this dependency is more mild than it sounds.

Given a set $V\subset S_{\lambda}$, we will denote the \emph{stable set of $V$ with respect to $\alpha$} by
\begin{equation}
    \Lambda^s_\lambda\left(\alpha, V\right):=V\cap\bigcap_{n=1}^\infty T_{a_1}^{-1}\circ\cdots\circ T_{a_n}^{-1}(V).
\end{equation}
This is the set of points $p\in V$ such that the trajectory $(T_{a_n}\circ\cdots\circ T_{a_1}(p))_{n=0}^\infty$ is in $V$. The set
\[T_{a_1}^{-1}(\Lambda^s_\lambda(\Gauss(\alpha),V))=\bigcap_{n=1}^\infty T_{a_1}^{-1}\circ\cdots\circ T_{a_n}^{-1}(V),\]
is precisely the set of points $q$ whose positive trajectory $(T_{a_n}\circ\cdots\circ T_{a_1}(q))_{n=1}^\infty$ is in $V$, but $q$ itself may not be in $V$. We compare the two sets as follows

\begin{proposition}
    \label{Neighborhood choice}
    There exists a compact set $K_\lambda\subset\recurRegion$ that only depends on $\lambda$, such that for any irrational $\alpha$, we have
    \begin{equation}\label{spectrum as stable locus-general}
        \recurRegion\cap\boundedLocus(\alpha)\subset T_{a_1}^{-1}\left(\Lambda^s_\lambda(\Gauss(\alpha),K_\lambda)\right).
    \end{equation}
    Furthermore, if $\mathcal A\subset\mathbb N$ is a finite subset and $\alpha\in Y_{\mathcal A}$ is of type $\mathcal A$, then with $K(\lambda,\mathcal A):=K_\lambda\cup\bigcup_{a\in\mathcal{A}}T_a^{-1}(K_\lambda)$, we have
    \begin{equation}\label{spectrum as stable locus}
        \recurRegion\cap\boundedLocus(\alpha)\subset\Lambda^s_\lambda(\alpha,K(\lambda,\mathcal A)).
    \end{equation}
\end{proposition}
\begin{proof}
    Let $K_\lambda$ be the set of points $(x,y,z)\in\recurRegion$ such that $\max(|x|,|y|)\le 2+\lambda$. 
    \begin{claim}
        \label{Neighborhood choice-preparation}
        Let $\lambda>0$ and $a\in\mathbb N$. If $p\in\recurRegion$ is such that $T_a(p)\in\recurRegion\setminus\Delta_{yz}$, then $T_a(p)\in K_\lambda$.
    \end{claim}
    \begin{proof}
    \renewcommand{\qedsymbol}{$\blacksquare$} 
        Let $p=(x_0,y_0,z_0)$. Observe that $\Delta_0$, $\Delta_x$, and $\Delta_y$ are all in $K_\lambda$, by Lemma~\ref{lem:size-bound-of-compact-pieces}. Thus, if $T_a(p)\in\recurRegion\setminus\Delta_{yz}$ yet $T_a(p)\notin K_\lambda$, then $T_a(p)\in\Delta_{xz}$. We aim to derive a contradiction from $T_a(p)\in\Delta_{xz}\setminus K_\lambda$ and $p\in\recurRegion$.
        
        As the $x$-coordinate of $T_a(p)$ is $y_0$, it follows that $|y_0|>2$ and hence $|x_0|\le 2$, since $p\in\recurRegion$. 
        Next, we have $\Delta_{xz}\setminus K_\lambda=\{|x|>2+\lambda,|y|\le 2,|z|>2\}\cap S_\lambda$, so $T_a(p)\in\Delta_{xz}\setminus K_\lambda$ implies $|y_0|>2+\lambda$. From the equation of the Markov surface, we have
        \[x_0^2+z_0^2-y_0\cdot x_0z_0 = 4+\lambda^2-y_0^2<0.\]
        In particular, $x_0\ne 0$, since otherwise $z_0^2<0$, which is absurd. 
        Summarizing, we have
        \begin{align*}
            0<|x_0|&\le 2, &
            |y_0|&>2+\lambda.
        \end{align*}
        
        Up to a sign-change map, assume that $y_0>2+\lambda$ and $x_0>0$. Let $y_0=2\cosh\varphi_0$ for some $\varphi_0>0$. For this fixed $y_0$, consider the hyperbola given by the points $(x,z)$ such that
        \[x^2+z^2-y_0\cdot xz=4+\lambda^2-y_0^2.\]
        Let $\epsilon_0>0$ be such that
        \[\cosh\epsilon_0=\sqrt{\frac{y_0^2-4}{y_0^2-4-\lambda^2}}.\]
        The branch of the hyperbola corresponding to $x>0$ is parametrized in $\theta\in\mathbb R$ as
        \begin{align*}
            x &= \frac{2}{\cosh\epsilon_0}\cdot\cosh\theta, &
            z &= \frac{2}{\cosh\epsilon_0}\cdot\cosh(\theta+\varphi_0).
        \end{align*}
        Then, the point $F_y(x,y_0,z)$ has parameter $\theta+\varphi_0$. Let $\theta_0$ be the parameter of $p=(x_0,y_0,z_0)$.

        Observe that $T_a(p)\in\Delta_{xz}\setminus K_\lambda$ implies $F_y^a(p)\in\Delta_{yz}\setminus K_\lambda$. So, writing $(x_a,y_a,z_a)=F_y^a(x_0,y_0,z_0)$, we have $|x_a|\le 2$. The parameter of this point is $\theta_0+a\varphi_0$, so we have
        \begin{align*}
            x_0&=\frac{2}{\cosh\epsilon_0}\cdot\cosh\theta_0 \le 2, &
            x_a&=\frac{2}{\cosh\epsilon_0}\cdot\cosh(\theta_0+a\varphi_0) \le 2.
        \end{align*}
        Each inequality turns to
        \begin{align*}
            |\theta_0| &\le \epsilon_0, &
            |\theta_0+a\varphi_0| &\le \epsilon_0,
        \end{align*}
        so $a\varphi_0\le 2\epsilon_0$ follows. On the contrary, we have
        \begin{align*}
            \cosh\varphi_0-\cosh(2\epsilon_0) &= \cosh\varphi_0-(2\cosh^2\epsilon_0-1) \\
            &= \frac{y_0}{2}-\left(2\cdot\frac{y_0^2-4}{y_0^2-4-\lambda^2}-1 \right)
            =\frac{((y_0-2)^2-\lambda^2)(y_0+2)}{2(y_0^2-4-\lambda^2)}>0,
        \end{align*}
        since $y_0>2+\lambda$. So $\varphi_0>2\epsilon_0\ge a\varphi_0$ follows, a contradiction to the fact that $\varphi_0>0$ and $a\ge 1$.
    \end{proof}

    For any point $p\in\recurRegion\cap\boundedLocus(\alpha)$, with the continued fraction expansion $\alpha=[a_1,a_2,\dots]$, we have $T_{a_1}(p)\in\recurRegion\cap\boundedLocus(\Gauss(\alpha))$, whence $T_{a_1}(p)\notin\Delta_{yz}$ (from Lemma~\ref{lem:avoided-region-yz}). By Claim~\ref{Neighborhood choice-preparation}, we have $T_{a_1}(p)\in K_\lambda$. We can inductively continue to show $T_{a_n}\cdots T_{a_1}(p)\in K_\lambda$ for all $n\ge 1$.

    Suppose $\alpha$ is of type $\mathcal A$. As $a_1\in\mathcal A$, the right hand side of \eqref{spectrum as stable locus-general} is a subset of the designated $K(\lambda,\mathcal A)$, and \eqref{spectrum as stable locus} follows readily.
\end{proof}

\begin{remark}
    If we pay attention to the lines of initial conditions $\INITIALLINE$, \eqref{spectrum as stable locus-general} simplifies to
    \begin{equation}
        \label{spectrum as stable locus-initline}
        \INITIALLINE\cap\boundedLocus(\alpha)\subset\Lambda^s_\lambda(\alpha,K_\lambda).
    \end{equation}
    This is because we have $\Sigma_{\lambda,\alpha}\subset[-2,2+\lambda]$ (see Lemma~4.3 and Example~4.12 of~\cite{BBL}) and hence $\INITIALLINE\cap\boundedLocus(\alpha)\subset K_\lambda$. 
    In particular, we have an improvement of~\cite[Proposition~4]{BIST1989}: For $E\in\Sigma_{\lambda,\alpha}$, the proposition claims that the $x$- and $y$-coordinates of $T_{a_n}\cdots T_{a_1}(\gamma_\lambda(E))$ are at most $2+\sqrt{8+\lambda^2}$ in absolute value, but our result reduces the bound to $2+\lambda$. 
\end{remark}
\begin{remark}
\label{rem:stable-set-description-of-spectrum}
    Notice that for any compact $K$ containing $K_\lambda$, we have 
    \[\Gamma_\lambda\cap\Lambda^s_\lambda(\alpha,K_\lambda) \subset
    \Gamma_\lambda\cap\Lambda^s_\lambda(\alpha,K) \subset
    \Gamma_\lambda\cap\boundedLocus(\alpha),\]
    and combining with~\eqref{spectrum as stable locus-initline} and Theorem~\ref{theorem relating spectrum to bounded orbit set}, we have that the spectrum $\Sigma_{\lambda,\alpha}$ is affine equivalent to the set
    \begin{equation}
    \label{eqn:stable-set-description-of-spectrum}
       \gamma_\lambda(\mathbb R)\cap\boundedLocus(\alpha)=\gamma_\lambda(\mathbb R)\cap\Lambda^s_\lambda(\alpha,K),
    \end{equation}
    and analogously for $\gamma_\lambda'$ as well. From $T_{a_1}(\Lambda^s_\lambda(\alpha,K))\subset\Lambda^s_\lambda(\Gauss(\alpha),K)$, applying $T_{a_1}$ further we have that $\Sigma_{\lambda,\alpha}$ is diffeomorphic (as a Cantor set) to the set
    \begin{equation}
    \label{eqn:stable-set-description-of-spectrum-gauss}
         T_{a_1}\left(\gamma_\lambda(\mathbb R)\right)\cap \Lambda^s_\lambda \left(\Gauss(\alpha), K\right),
    \end{equation}
    and analogously for $\gamma_\lambda'$ as well.
\end{remark}

\subsection{Contraction of the Cone Field in a Neighborhood}
By considering inverse iterations of trace maps, we can ensure that these iterations uniformly expand vectors in $\stableCone$. Referring to the notation from Proposition~\ref{Neighborhood choice}, as a consequence of Lemma~\ref{uniformly expanding: preliminary} in the appendix, we have

\begin{proposition}\label{prop: cone condition for trace maps}

Let $\lambda>0$, $\mathcal A
\subset \mathbb N$ be finite and let $R>0$ be such that the ball $B_R(0)$ contains the set $K(\lambda,\mathcal A)$ from Proposition~\ref{Neighborhood choice}. 
  There is an $\epsilon_0=\epsilon_0(\lambda, R)>0$ so that for any compact $V\subset B_{\epsilon_0}\left(\recurRegion\cap B_{R}(0)\right)$, the collection of maps $\mathcal T_{\mathcal A}$ satisfies a common cone condition with respect to $\stableCone$ restricted over $V$. 
\end{proposition}
\begin{proof}
    From Lemma~\ref{uniformly expanding: preliminary} in the Appendix, we reduce to showing that $\mathcal T_{\mathcal A}^{-1}$ eventually contracts $\stableCone$ and $\mathcal T_{\mathcal A}$ eventually contracts $(\stableCone)^\ast$. 

    Observe first, from Theorem~\ref{main invariant cones}, that for any $a,b\in\mathbb N$, we have
    \begin{align}
        \left(T_a^{-1}\circ T_b^{-1}\right)_\ast \stableCone &\subset\mathrm{int}(\stableCone), &
        \left(T_b\circ T_a\right)_\ast(\stableCone)^\ast &\subset\mathrm{int}((\stableCone)^\ast),
        \label{eqn:step-2-stabilities}
    \end{align}
and
    \begin{align}
        \left(T_a^{-1}\right)_\ast\stableCone &\subset\stableCone, &
        \left(T_a\right)_\ast(\stableCone)^\ast &\subset(\stableCone)^\ast.
        \label{eqn:step-1-stabilities}
    \end{align}

    For any $n\geq 2$, and any $n$-many maps $T_{a_1},\ldots,T_{a_n}\in\mathcal{T}_{\mathcal A}$, we observe that the $n$-step image cone $(T_{a_1}^{-1}\circ\cdots\circ T_{a_n}^{-1})_\ast\stableCone$ is contained in a $2$-step image cone $(T_{a_1}^{-1}\circ T_{a_2}^{-1})_\ast\stableCone$, by iterating \eqref{eqn:step-1-stabilities}. These $2$-step  image cones, by \eqref{eqn:step-2-stabilities}, are strict subcones of $\stableCone$, making positive angles between the boundary lines. By compactness of $V$ and finiteness of the alphabet $\mathcal{A}$, we can find an angle $\beta>0$ that provides a lower bound for the angles that these boundary lines make. This $\beta$, together with $n_0=2$, forms all necessary data to check eventual uniform contraction of $\stableCone$ by $\mathcal{T}_{\mathcal A}^{-1}$. We argue similarly for $(\stableCone)^\ast$.
\end{proof}

\begin{remark}
    If we only pay attention to compact subsets of the recurrence region, the radius $R>0$ is not strictly necessary, and it only controls the size of the neighborhood where such cone field can extend. The specific choice of $R$, such that $B_R(0)$ contains $K(\lambda,\mathcal A)$ of Proposition~\ref{Neighborhood choice}, is to ensure that $\Lambda^s_\lambda(\alpha,V)\neq\emptyset$, where say, $V$ is the closed $\frac12\epsilon_0$-neighborhood of $\recurRegion\cap B_{R}(0)$, which is crucial to build stable manifolds in Section~\ref{Section: Local Dimension} below.
\end{remark}

\begin{remark}
This proposition also gives an alternative proof of Theorem~\ref{theorem: Cantat}, due to Cantat, above.
\end{remark}

This concludes the preliminary dynamical setup. We now start estimating and comparing the dimensions of the spectra $\Sigma_{\lambda,\alpha}$ and $\Sigma_{\lambda, \Gauss(\alpha)}$ for irrationals $\alpha$ of bounded type.

\section{Estimating Local Dimension through Stable Manifold Theory}\label{Section: Local Dimension}

Our goal in this section is to consider the bounded locus $\boundedLocus(\alpha)$ intersected with two arbitrary transverse compact curves, and to compare the (local) Hausdorff dimensions of these intersections. To this end, we investigate the stable manifolds of points of $\recurRegion$ whose orbits remain bounded. We develop this theory first, and then derive the dimension consequence of interest.

 For the rest of this section, $\mathcal A\subset \mathbb N$ is a fixed finite set, and $\lambda>0$ and $R>0$ are fixed as in Proposition~\ref{prop: cone condition for trace maps}. Recalling \eqref{e: type A irrational numbers}, we say that $\alpha$ is an irrational of \emph{type} $\mathcal A$ if $\alpha\in Y_{\mathcal A}$. 

\subsection{Existence of Stable Manifolds for the Trace Maps}
We now consider stable sets for the sequence of trace maps $T_{a_1},T_{a_2},\dots$ encoded by the continued fraction expansion $\alpha=[a_1,a_2,\dots]$ of an irrational $\alpha\in(0,1)$. 

Given $n\geq 1$, we let 
\begin{equation}\label{e: multicomp notation}
    \multicompshort:=T_{a_n}\circ\cdots\circ T_{a_1}.
\end{equation}
We set
\begin{equation}
\label{e: global stable manifold on Markov surface}
   W^s(\alpha; p):=\left\{q\in S_\lambda: \lim_{n\rightarrow \infty}d\left(\multicompshort(p), \multicompshort(q)\right)=0\right\},
\end{equation}
and refer to this set as the $\alpha$-\emph{stable set} at $p$. We also set
\begin{equation}
    W^s(\alpha; V):=\bigcup_{p\in \Lambda^s_\lambda\left(\alpha, V\right)} W^s(\alpha; p),
\end{equation}
for $V\subset S_\lambda$.

Provided that we operate within a region of $S_\lambda$ where our cone condition is defined, the stable sets have a familiar structure from classical stable manifold theory. First, as a direct consequence of Proposition~\ref{prop: cone condition for trace maps} and Lemma~\ref{appendix intersection of cone lemma}, for any sufficiently small $\epsilon=\epsilon(R)>0$, if $V\subset B_{\epsilon}\left(\recurRegion\cap B_R(0)\right)$ is compact, then for any $p\in \Lambda^s_\lambda(\alpha,V)$, the set
\begin{equation}
    E^s(\alpha; p):= \bigcap_{n=1}^\infty D\left(\multicompshort\right)^{-1}\left(\stableCone\left(\multicompshort(p)\right)\right)
\end{equation}
is a one-dimensional subspace of $T_pS_\lambda$ that varies continuously in $p$.

\begin{proposition}[Stable Manifold Theorem]\label{prop: stable manifold theorem for trace maps}
There is an $\epsilon_0=\epsilon_0(\mathcal A, R)>0$ such that if $V$ is a compact set contained in the $\epsilon_0$-neighborhood of $\recurRegion\cap \overline{B_R(0)}$ and $\alpha$ is an irrational of type $\mathcal A$, then for any $\epsilon\in(0,\epsilon_0)$ and $p\in \Lambda^s_\lambda(\alpha, V)$, the stable set $W^s(\alpha;p)$ satisfies the following properties:
\begin{enumerate}[(a)]
    \item We have $T_{a_1}(W^s(\alpha;p))=W^s(\Gauss(\alpha);T_{a_1}(p))$, and if $l<a_1$, then $F_y^l(W^s(\alpha;p))=W^s((\frac1\alpha-l)^{-1};F_y^l(p))$. (Recall: $F_y(x,y,z)=(z,y,yz-x)$, and $T_a=\sigma_{xy}F_y^a$.)
    \item $W^s(\alpha;p)$ is an injectively immersed $C^1$ curve that is tangent to $E^s(\alpha; p)$ at $p$.
    \item The $\epsilon$-disk in $W^s(\alpha; p)$ centered at $p$ varies continuously in $p\in \Lambda^s_\lambda(\alpha, V)$ in the $C^1$ topology.
    \item $W^s(\alpha; p)\cap W^s(\alpha; q)\neq \emptyset$ if and only if $W^s(\alpha; p)=W^s(\alpha; q)$.
    
    \item Denoting the $\epsilon$-disk of $W^s(\alpha;p)$ centered at $p$ by $W^s_\epsilon(\alpha;p)$, we have 
            \begin{equation}
                \mathrm{diam}\left(\multicompshort(W^s_\epsilon(\alpha;p))\right)\to 0
            \end{equation}
   as $n\to \infty$, and the convergence is uniform in $\alpha\in Y_{\mathcal A}$ and $p\in\Lambda^s_\lambda(\alpha,V)$. Moreover, for any $\delta>0$, there is an $\epsilon'>0$ such that 
    \begin{equation}
      W^s_{\epsilon'}(\alpha; V)  \subset \Lambda^s_\lambda(\alpha, B_{\delta}(V)),
    \end{equation}
    where 
    \begin{equation}
        W^s_{\epsilon'}(\alpha; V):=\bigcup_{p\in \Lambda^s_\lambda(\alpha,V)}W^s_{\epsilon'}(\alpha;p).
    \end{equation}
\end{enumerate}
\end{proposition}

Given this proposition, we will refer to  $W^s(\alpha;p)$ as the $\alpha$-\emph{stable manifold} at $p$. At times, we will drop the ``$\alpha$'' from the terminology when $\alpha$ is fixed. A more general Stable Manifold Theorem, for families of maps satisfying a common cone condition, is stated in Appendix~\ref{appendix section: Existence and Regularity of Non-stationary Stable Laminations}. The proposition above lists only the properties needed for our arguments, while Theorem~\ref{appendix stable manifold theorem} gives the general statement. 

\begin{remark}
\label{rem:length-of-stable-piece}
    Notice that by compactness and continuity, there is a lower bound on the lengths of the curves $W^s_\epsilon(\alpha;p)$ that is dependent on $\epsilon$ but uniform in $p$ and $\alpha\in Y_{\mathcal A}$.
\end{remark}

More importantly, the collection of local stable manifolds forms a $C^1$ regular lamination, in the following sense.
\begin{proposition}\label{proposition on foliation extension}
Let $K\subset\recurRegion$ be compact. Then, for any $\alpha$ of type $\mathcal A$ and $\epsilon>0$ sufficiently small, the collection of curves $W^s_\epsilon(\alpha; K)$ can be included in a $C^1$ foliation.  
\end{proposition}

In fact, this is a key ingredient of the paper: it is handled formally, for more general non-stationary hyperbolic systems, by Theorem~\ref{appendix t: regularity of foliation} in Appendix~\ref{appendix section: Existence and Regularity of Non-stationary Stable Laminations}. We emphasize that, while the existence of such stable manifolds follows from standard results, the regularity of such laminations has not been addressed before in this non-stationary context.

\subsection{Dimension Consequences from the Stable Manifold Theory}

Given a set $U\subset \mathbb R^n$ and $p\in U$, we define the \emph{local Hausdorff dimension} of $U$ at $p$~\cite[\S{3}]{JurgensenStaiger} to be
\begin{equation}
   \dim_H^{\mathrm{loc}}(U,p):= \lim_{\epsilon\to 0} \dim_H\left(U\cap B_\epsilon(p)\right). 
\end{equation}
We now present the formal statement we wish to prove. 

\begin{theorem}\label{theorem on diffeomorphism construction}
   Let $\alpha\in Y_{\mathcal A}$. Suppose $V=\overline{B_R(0)}\cap\recurRegion$ for $R>0$, and $\tau$ and $\tau'$ are disjoint compact $C^1$ curves contained in $V$ that are transverse to the interior of $\stableCone$. Suppose that $p\in \tau\cap \Lambda^s_\lambda(\alpha,V)$ and that the stable manifold $W^s(\alpha; p)$ of $p$ intersects $\tau'$. 
   Then, we have
    \begin{equation}
        \dim_H^{\mathrm{loc}}\left(\tau \cap \Lambda^s_\lambda(\alpha, V), p  \right)\leq \dim_H\left( \tau' \cap \boundedLocus(\alpha)\right).
    \end{equation}
\end{theorem}
\begin{proof}

Let $q\in W^s(\alpha; p)\cap \tau'$. If $p$ is isolated in $\tau \cap \Lambda^s_\lambda(\alpha, V)$, the result is trivial, so suppose not. 

Let us first consider the case where the segment of the stable manifold connecting $p$ and $q$, denoted by $[p,q]_{W^s(\alpha;p)}$, is contained in $W^s_{\epsilon}(\alpha; p)$, for some small $\epsilon$. Letting $\epsilon'$ be small, we assume that $\epsilon$ is small enough (depending on $\epsilon'$) so that $W^s_{\epsilon}(\alpha; V)\subset \Lambda^s_\lambda\left(\alpha, B_{\epsilon'}(V)\right)$, which can be done by Proposition~\ref{prop: stable manifold theorem for trace maps}(e). We also take $\epsilon'$ small enough so that $C^s_\lambda$ is defined over $B_{\epsilon'}(V)$.

As a consequence, provided that $\epsilon'$ is small enough, each curve $W^s_{\epsilon}(\alpha;p)$ is tangent to the interior of the cone field $\stableCone$, where it is defined, and hence transverse to the curves $\tau$ and $\tau'$, wherever an intersection may exist. The angle of transversality is also uniform due to the eventual uniform cone contraction of $\stableCone$ by $\mathcal T^{-2}_{\mathcal A}$.

By continuity of $W^s_\epsilon(\alpha; p)$ in $p$, there is a small $\delta>0$ so that if $p'\in B_{\delta}(p)\cap \tau \cap \Lambda^s_\lambda(\alpha, V)$, then $W^s_{\epsilon}(\alpha; p')$ must also intersect $\tau'$, and in particular must contain a segment connecting $p'\in\tau$ to some $q'\in\tau'$ that is $C^1$ close to $[p,q]_{W^s(\alpha;p)}$. 

Thus, for any choice of small $\delta$, one can consider the holonomy map
\begin{equation}
  H_{p,q}: B_{\delta}(p)\cap \tau \cap \Lambda^s_\lambda(\alpha, V)\to \tau'  
\end{equation}
defined by these segments as $p'$ ranges over $B_\delta(p)\cap\tau\cap\Lambda^s_\lambda(\alpha,V)$, where $H_{p,q}(p')=q'$ (see Figure~\ref{Figure: Local holonomy map figure}). Its image lies in a small neighborhood of $q$ in $\tau'$, and $H_{p,q}$ is injective by taking $\delta$ smaller if necessary. 

Now, the collection of curves $\bigcup W^s_\epsilon(\alpha;p')$, with union taken over $p'\in B_\delta(p)\cap \tau\cap\Lambda^s_\lambda(\alpha, V)$, is contained in $W^s_\epsilon(\alpha;V)$, and if $\epsilon$ is small enough, this collection of curves can be included in a $C^1$ foliation, by Proposition~\ref{proposition on foliation extension}. As a consequence, $H_{p,q}$ extends to a $C^1$ diffeomorphism, and hence, with $\mathrm{Image}(H_{p,q})=H_{p,q}\left( B_{\delta}(p)\cap \tau \cap \Lambda^s_\lambda(\alpha, V)\right)$, we have
\begin{equation}
    \dim_H\left( B_{\delta}(p)\cap \tau \cap \Lambda^s_\lambda(\alpha, V)\right)= \dim_H\left(\mathrm{Image}(H_{p,q})  \right)\leq \dim_H\left( \tau' \cap   \boundedLocus(\alpha)\right),
\end{equation}
where the last inequality follows since $\mathrm{Image}(H_{p,q})\subset \tau'\cap W^s(\alpha;V)\subset \tau'\cap\boundedLocus(\alpha)$. The result follows in this case. 

Now let us suppose that $[p,q]_{W^s(\alpha;p)}$ is of arbitrary length. For $n$ sufficiently large, the segment of $W^s\left(\Gauss^n(\alpha);\multicompshort(p)\right)$ connecting $\multicompshort(p)$ and $\multicompshort(q)$ is contained in a small ball of this stable manifold centered at $\multicompshort(p)$. Then, proceeding as in the previous case gives 
\begin{equation}
\label{local dimH comparison in the future}
    \dim_H\left( B_{\delta'}\left(\multicompshort(p)\right)\cap \multicompshort(\tau) \cap \Lambda^s_\lambda\left( \Gauss^n(\alpha), V\right) \right)\leq \dim_H\left(\multicompshort(\tau')\cap \boundedLocus\left(\Gauss ^n(\alpha)  \right)\right)
\end{equation}
for some small $\delta'>0$. Observe that
\begin{align*}
  (\multicompshort)^{-1}(\Lambda^s_\lambda(\Gauss^n(\alpha),V)) &= (\multicompshort)^{-1}(V)\cap\bigcap_{k\ge 1}(\multicompshort[n+k])^{-1}(V) \\
  &\supset \Lambda^s_\lambda(\alpha,V).
\end{align*}
So, letting $\delta$ be so small that $B_{\delta}(p)\subset \left(\multicompshort\right)^{-1}\left(B_{\delta'}\left(  \multicompshort(p)\right)  \right)$, and since the dimension of sets are invariant under $\left(\multicompshort\right)^{-1}$, we have 
\begin{align*}
    &\dim_H\left( B_{\delta}(p)\cap \tau \cap \Lambda^s_\lambda(\alpha,V)\right) \\
    &\leq \dim_H\left( \left(\multicompshort\right)^{-1}\left(B_{\delta'}\left(  \multicompshort(p)\right)  \right)\cap \tau\cap  (\multicompshort)^{-1}(\Lambda^s_\lambda(\Gauss^n(\alpha),V))\right)\\
    &=\dim_H\left( B_{\delta'}\left(\multicompshort(p)\right)\cap \multicompshort(\tau) \cap \Lambda^s_\lambda\left( \Gauss^n(\alpha), V\right) \right)\\
    &\le \dim_H\left(\multicompshort(\tau')\cap \boundedLocus\left(\Gauss ^n(\alpha)  \right)\right) &\text{by \eqref{local dimH comparison in the future}} \\
    &=\dim_H(\tau'\cap\boundedLocus(\alpha)),
\end{align*}
as desired.
\end{proof}

\begin{figure}[h]
   \begin{center}
    
   \begin{tikzpicture}[scale=5.9]

\draw[red] (-0.75 ,-0.12) -- (0.75,-0.12)node[above, right]{\scriptsize $W^s_\epsilon\left(\alpha; p'\right)$};

\draw[red] (-0.75, 0) -- (.75,0) node[above, right]{\scriptsize $W^s_\epsilon\left(\alpha; p\right)$};


\filldraw[black] (-0.5,0) circle (.5pt) node[below right]{\scriptsize $p$};

\filldraw[black] (0.5,0) circle (.5pt) node[above right]{\scriptsize $q$};

\filldraw[black] (-0.5,-0.12) circle (.5pt) node[below right]{\scriptsize $p'$};

\filldraw[black] (0.5,-0.12) circle (.5pt) node[below left]{\scriptsize $H_{p,q}(p')=q'$};


\draw[black, very thick]  (-0.5,-0.45) -- (-0.5,0.45) node[below right]{\scriptsize$\tau$};

\draw[black, very thick]  (0.5, -0.45) -- (0.5, 0.45) node[below right]{\scriptsize$\tau'$};


\draw (-0.5,0) circle (8pt);

\coordinate[label=left: \scriptsize $B_{\delta}(p)$] (C) at (-0.75, 0.175);


\draw[black,->] (-0.4, -0.5) -- (0.4, -0.5);

\coordinate[label=below: \scriptsize $H_{p,q}$] (C) at (0, -.5);

\coordinate[label=above: \scriptsize $\ \ \ \ \text{$[p,q]_{W^s(\alpha;p)}$} $] (C) at (0, 0);

\end{tikzpicture}

\caption{Illustration of the local holonomy map $H_{p,q}: B_{\delta}(p)\cap \tau\cap \Lambda^s_\lambda(\alpha, V)\rightarrow \tau'$ constructed in the proof of Theorem~\ref{theorem on diffeomorphism construction}.}
    \label{Figure: Local holonomy map figure}

    \end{center}
\end{figure}

\begin{remark}
    One of the essential points of the above proof is that the holonomy map $H_{p,q}$ constructed above extends to a $C^1$ diffeomorphism. Hence, this map gives a way to diffeomorphically ``transfer'' the germ $(\tau,p)$ of a curve through $p$ to the germ $(\tau',q)$ of a curve through $q$, along stable manifolds. We stress that the result on local Hausdorff dimension in Theorem~\ref{theorem on diffeomorphism construction} is an application of this principle.
\end{remark}

\section{Crossings of Stable Manifolds}\label{s: existence of intersection of the stable manifolds}

Our goal in this section is to show that the stable manifolds of points in the recurrence region reach the lines of initial conditions, so that Theorem~\ref{theorem on diffeomorphism construction} can be applied to compare the dimensions of the spectra $\Sigma_{\lambda,\alpha}$ and $\Sigma_{\lambda,\Gauss(\alpha)}$. Recall that these spectra are diffeomorphic to the following intersections:
\begin{align*}
    \Sigma_{\lambda,\alpha}&\cong T_{a_1}(\gamma_\lambda(\mathbb R))\cap\boundedLocus(\Gauss(\alpha)) \\
    &\cong T_{a_1}(\gamma_\lambda'(\mathbb R))\cap\boundedLocus(\Gauss(\alpha)),\\
    \Sigma_{\lambda,\Gauss(\alpha)} &\cong \gamma_\lambda(\mathbb R)\cap\boundedLocus(\Gauss(\alpha)) \\
    &\cong \gamma_\lambda'(\mathbb R)\cap\boundedLocus(\Gauss(\alpha)),
\end{align*}
where $a_1$ is the first term in the continued fraction $\alpha=[a_1,a_2,\dots]$. 

For the rest of this section, $\mathcal A\subset\mathbb N$ is a fixed finite set, and $\alpha$ is an irrational of type $\mathcal A$. We recall the level sets
\begin{align*}
    \INITIALLINE=\INITIALLINE[x]^+ &= \{x=2\}\cap S_\lambda, &
    \INITIALLINE[x]^- &= \{x=-2\}\cap S_\lambda, \\
    \INITIALLINE[y]^+ &= \{y=2\}\cap S_\lambda, & 
    \INITIALLINE[y]^- &= \{y=-2\}\cap S_\lambda,
\end{align*}
where $\INITIALLINE=\gamma_\lambda(\mathbb R)\sqcup\gamma_\lambda'(\mathbb R)$, and refer to $\INITIALLINE$ as the \emph{lines of initial conditions}. We show that the stable manifolds of points in $\boundedLocus(\Gauss(\alpha))$ cross between $\INITIALLINE$ and $T_{a_1}(\INITIALLINE)$, as follows.
\begin{theorem}
\label{lem:bounded-loci-to-spectra-main}
    Let $\alpha=[a_1,a_2,\dots]\in Y_{\mathcal A}$ be an irrational of type $\mathcal A$. For any $p\in\INITIALLINE\cap\boundedLocus(\Gauss(\alpha))$, the stable manifold $W^s(\Gauss(\alpha);p)$ intersects $T_{a_1}(\INITIALLINE)$. Conversely, for any $p\in T_{a_1}(\INITIALLINE)\cap\boundedLocus(\Gauss(\alpha))$, the stable manifold $W^s(\Gauss(\alpha);p)$ intersects $\INITIALLINE$.
\end{theorem}

The rest of this section is dedicated to proving this theorem. 
\subsection{Intersections with the Level Sets}

Throughout this section, for a point $(x,y,z)\in S_\lambda$, we write $\tilde{z}:=xy-z$; this is the second solution to the defining equation of $S_\lambda$, with $x,y$ fixed:
\[P(x,y,Z)-\lambda^2=Z^2-xy\cdot Z+(x^2+y^2-4-\lambda^2)=0.\]
Also, $\tilde{z}$ appears in descriptions of \emph{inverse} maps. For instance, 
\begin{align*}
    T_1^{-1}(x,y,z) &= (\tilde{z},x,y), &
    F_y^{-1}(x,y,z) &= (\tilde{z},y,x).
\end{align*}

We begin with the following lemma.
\begin{lemma}
\label{the semi intersection theorem}
    Let $\alpha\in(0,1)\setminus\mathbb Q$ be of bounded type, and let $p\in\boundedLocus(\alpha)\cap\recurRegion$.
    \begin{enumerate}[(a)]
        \item If $p\in\recurRegion^x$, then the $\alpha$-stable manifold of $p$ intersects both $\INITIALLINE[x]^+$ and $\INITIALLINE[x]^-$.
        \item If $p\in\recurRegion^y$, then the $\alpha$-stable manifold of $p$ intersects both $\INITIALLINE[y]^+$ and $\INITIALLINE[y]^-$.
    \end{enumerate}
\end{lemma}
\begin{proof}
    Pick any point $p\in\boundedLocus(\alpha)\cap\recurRegion^x$ and its stable manifold $W^s(\alpha;p)$. 
    
    As $\alpha$ is of bounded type, the bounded locus $\boundedLocus(\alpha)$ intersects the recurrence region $\recurRegion$ in a bounded subset, and there is a uniform positive lower bound of the angle that the foliation $dx=0$ and the stable distribution $E^s(\alpha;-)$ make. Due to that, the increase of $x$-coordinate along the arc-length parametrization is uniformly bounded below by a positive number. Thus, if the stable manifold stays within the region $x<2$ (or $x>-2$) forever, then it must have a finite length, which contradicts the fact that the local stable manifolds at points of $\boundedLocus(\alpha)\cap\recurRegion$ have a uniform lower bound on their length (see Remark~\ref{rem:length-of-stable-piece}).
   The same argument applies to points $p\in\boundedLocus(\alpha)\cap\recurRegion^y$, with the conclusion that the manifold must intersect $\INITIALLINE[y]^\pm$.
\end{proof}

Next, we introduce some terminology, and establish some technical lemmas. A \emph{$\stableCone$-curve} is a $C^1$ curve in the domain $\mathrm{dom}(\stableCone)$ of $\stableCone$ (a neighborhood of the recurrence region $\recurRegion$) that is tangent to the interior of $\stableCone$. 

We say a $\stableCone$-curve $\eta\colon I\to\mathrm{dom}(\stableCone)$ is \emph{proactive} if it satisfies the following conditions:
\begin{enumerate}[(i)]
    \item If there is $t_0\in I$ such that $\eta(t_0)\in\recurRegion^x$, then there are $t_1,t_2\in I$, having $t_0$ between them (not strictly, so that we might have $t_0=t_1$ or $t_0=t_2$), such that $\eta(t_1)\in\INITIALLINE[x]^-$ and $\eta(t_2)\in\INITIALLINE[x]^+$.
    \item If there is $t_0\in I$ such that $\eta(t_0)\in\recurRegion^y$, then there are $t_1,t_2\in I$, having $t_0$ between them (not strictly), such that $\eta(t_1)\in\INITIALLINE[y]^-$ and $\eta(t_2)\in\INITIALLINE[y]^+$.
\end{enumerate}
Observe that this property is invariant under the sign-change maps $\tau_1$~\eqref{e: sign-change 1} and $\tau_2$~\eqref{e: sign-change 2}.

By Lemma~\ref{the semi intersection theorem}, the full $\alpha$-stable manifold of any point in $\recurRegion\cap\boundedLocus(\alpha)$ is an example of a proactive $\stableCone$-curve. Such a manifold actively intersects other regions of $\recurRegion$ as well, as the following Intersection Lemmas suggest.

\begin{lemma}[Intersection Lemma~1]
    \label{travel to the future}
    Let $\eta$ be a continuous curve in $\recurRegion^y$ that avoids $F_y^{-1}(\outerSpace)$ and intersects both level sets $\INITIALLINE[y]^\pm$. Then $\eta$ intersects either 
    \[\Delta_0=\{|x|\leq 2,|y|\leq 2\}\cap S_\lambda,\quad\text{ or }\quad\{|y|\leq 2,|z|\leq 2\}\cap S_\lambda.\]
\end{lemma}

\begin{lemma}[Intersection Lemma~2]
    \label{travel to the past}
    Let $\eta$ be a proactive $\stableCone$-curve that avoids $F_y^{-1}(\outerSpace)$ and intersects the level set $\INITIALLINE[x]^+$. Then $\eta$ intersects $\{|\tilde{z}|\leq 2\}\cap S_\lambda$.
\end{lemma}

The proofs of these lemmas are postponed to Section~\ref{sec:proofs-of-intersection-lemmas} below. We first show what they imply. 

\subsection{Proof of the Crossing Property}

Together, these lemmas yield the following proposition.

\begin{proposition}
\label{bi-intersection of stable manifold}
    Let $\alpha\in(0,1)\setminus\mathbb Q$ be of bounded type. For any $p\in\boundedLocus(\alpha)\cap\recurRegion$, the $\alpha$-stable manifold of $p$ intersects both $\recurRegion^x$ and $\recurRegion^y$ (perhaps at distinct points).
\end{proposition}
\begin{proof}[Proof, assuming Lemmas~\ref{travel to the future} and~\ref{travel to the past}]
First we show that, if $p\in\recurRegion\cap \boundedLocus(\alpha)$, then $W^s(\alpha;p)$ intersects $\recurRegion^x$. This is obvious if $p\in\recurRegion^x$, so we suppose $p\in\recurRegion^y$. Observe that
\begin{enumerate}[(i)]
    \item the stable manifold is a continuous curve,
    \item the manifold avoids $F_y^{-1}(\outerSpace)$ by Lemma~\ref{outer space}, and
    \item the manifold must intersect both $\INITIALLINE[y]^+$ and $\INITIALLINE[y]^-$ by Lemma~\ref{the semi intersection theorem}(b).
\end{enumerate}
By Lemma~\ref{travel to the future}, a piece of the manifold $W^s(\alpha; p)$ that connects $\INITIALLINE[y]^+$ and $\INITIALLINE[y]^-$ must contain a point whose $x$-coordinate or $z$-coordinate has absolute value $\leq 2$. In the former case, $W^s(\alpha; p)$ intersects $\recurRegion^x$, as needed.

Otherwise, we introduce a transformation $X$ of the stable manifold that essentially sends the manifold to the future. Let
\[
    X:=\begin{cases} T_1 & (a_1=1) \\ F_y & (a_1\ge 2) \end{cases},
\]
and
\[
    \alpha':=\begin{cases} \Gauss(\alpha) & (a_1=1) \\ (\frac1\alpha-1)^{-1} & (a_1\ge 2) \end{cases} = \begin{cases}
        [a_2,a_3,\dots] & (a_1=1) \\
        [a_1-1,a_2,a_3,\dots] & (a_1\ge 2)
    \end{cases}.
\]
Then, by Proposition~\ref{prop: stable manifold theorem for trace maps}(a), we have
\[X(W^s(\alpha;p))=W^s(\alpha';X(p)).\]
Meanwhile,
\[X(\{|y|\le 2,|z|\le 2\}\cap S_\lambda)=\Delta_0,\]
so given that the `past' stable manifold $W^s(\alpha;p)$ intersects $\{|y|\le 2,|z|\le 2\}\cap S_\lambda$, the `future' stable manifold $W^s(\alpha';X(p))$ must intersect $\Delta_0$. Observe that
\[X(\recurRegion^x)=\{|\tilde{z}|\leq 2\}\cap S_\lambda.\]
The stable manifold $W^s(\alpha';X(p))$ satisfies the following features:
\begin{enumerate}[(i)]
    \item the manifold is tangent to the stable cone field $\stableCone$,
    \item the manifold avoids $F_y^{-1}(\outerSpace)$ by Lemma~\ref{outer space}, and
    \item the manifold is proactive by Lemma~\ref{the semi intersection theorem}; as it intersects $\recurRegion^x$, it intersects $\INITIALLINE[x]^+$.
\end{enumerate}
Hence by Lemma~\ref{travel to the past}, $W^s(\alpha';X(p))$ intersects $\{|\tilde{z}|\le 2\}\cap S_\lambda$, so that $W^s(\alpha;p)$ intersects $\recurRegion^x$, if $p\in\recurRegion^y\cap\boundedLocus(\alpha)$.

Next, we show that if $p\in \recurRegion\cap\boundedLocus(\alpha)$, then $W^s(\alpha; p)$ intersects $\recurRegion^y$. To see this, we take the $T_{a_1}$-image of the stable manifold $W^s(\alpha;p)$ to have
\[T_{a_1}(W^s(\alpha;p))=W^s(\Gauss(\alpha);T_{a_1}(p)).\]
From $p\in\recurRegion\cap\boundedLocus(\alpha)$, we see that $T_{a_1}(p)\in\recurRegion\cap\boundedLocus(\Gauss(\alpha))$. As shown above, the manifold $W^s(\Gauss(\alpha);T_{a_1}(p))$ intersects $\recurRegion^x$. Together with
the fact that $T_{a_1}(\recurRegion^y)=\recurRegion^x$,
we conclude that $W^s(\alpha;p)$ intersects $\recurRegion^y$.
\end{proof}

This now allows us to prove Theorem \ref{lem:bounded-loci-to-spectra-main}.
\begin{proof}[Proof of Theorem~\ref{lem:bounded-loci-to-spectra-main}]
    Let $p\in\INITIALLINE\cap\boundedLocus(\Gauss(\alpha))$. Since $T_{a_1}^{-1}(\INITIALLINE)=\INITIALLINE[y]^+$, we have
    \[T_{a_1}^{-1}(p)\in\INITIALLINE[y]^+\cap\boundedLocus(\alpha)\subset\recurRegion.\]
    Furthermore, we have
    \[T_{a_1}^{-1}(W^s(\Gauss(\alpha);p))=W^s(\alpha;T_{a_1}^{-1}(p)),\]
    and this stable manifold intersects $\recurRegion^x$, by Proposition~\ref{bi-intersection of stable manifold}. By Lemma~\ref{the semi intersection theorem}(a), this implies that the `past' manifold $W^s(\alpha;T_{a_1}^{-1}(p))$ intersects $\INITIALLINE$. Thus, the `present' manifold $W^s(\Gauss(\alpha);p)$ intersects $T_{a_1}(\INITIALLINE)$.

    Conversely, let $p\in T_{a_1}(\INITIALLINE)\cap\boundedLocus(\Gauss(\alpha))$. As before, we have
    \[T_{a_1}^{-1}(p)\in\INITIALLINE\cap\boundedLocus(\alpha)\subset\recurRegion.\]
    The `past' manifold $W^s(\alpha;T_{a_1}^{-1}(p))$ intersects $\recurRegion^y$, by Proposition~\ref{bi-intersection of stable manifold}. By Lemma~\ref{the semi intersection theorem}(b), the manifold intersects $\INITIALLINE[y]^+=T_{a_1}^{-1}(\INITIALLINE)$ as well. Therefore, the `present' manifold $W^s(\Gauss(\alpha);p)$ intersects $\INITIALLINE$.
\end{proof}

\subsection{Proofs of the Main Intersection Lemmas}
\label{sec:proofs-of-intersection-lemmas}
We now prove Lemmas \ref{travel to the future} and \ref{travel to the past}.
\subsubsection{Proof of Lemma~\ref{travel to the future}}
We begin with the proof of Lemma~\ref{travel to the future}. Observe that
    \[\recurRegion^y=\Delta_{0}\sqcup\Delta_x\sqcup\Delta_{xz}.\]
    If $\eta$ intersects $\Delta_0$ or $\Delta_x$, then we are done, because
    \begin{align*}
        \Delta_0 &= \{|y|\le 2,|x|\le 2\}\cap S_\lambda, \\
        \Delta_x &\subset \{|y|\le 2,|z|\le 2\}\cap S_\lambda.
    \end{align*}
    So assume that $\eta$ intersects $\Delta_{xz}$.
Up to a sign-change map, we may assume that $\eta$ intersects $\Delta_{xz}^{++}$. Consider the function 
    \[g(x,y,z)=\min\{x-2,z-2\}.\]
    Since $x>2$ and $z>2$ on $\Delta_{xz}^{++}$, we see that $g>0$ on $\Delta_{xz}^{++}$; in particular, a point $q$ in $\eta$ has $g(q)>0$.
    
    Suppose $p=(x,y,z)$ is a point in $\eta\cap\INITIALLINE[y]^-$. We claim $g(p)<0$. Suppose otherwise; if $g(p)\ge 0$, then we must have $x\ge 2$ and $z\ge 2$, so $x+z\ge 4$ follows. Let $F_y(p)=(x',y',z')$, so that $x'=z$, $y'=y=-2$, and
    \[z'=yz-x=-2z-x=-z-(x+z)\le -z-4.\]
    Then, we have that $x'=z\ge 2$ and $|y'|=2\ge 2$ which imply 
    \[-z'\ge z+4>z=x'\ge 2=|y'|,\]
    so that $F_y(p)\in\outerSpace$, and hence $p\in F_y^{-1}(\outerSpace)\cap\eta$, a contradiction. 

    This variation of sign of $g$ along $\eta$ leads us to find a point $p'=(x_0,y_0,z_0)$ in $\eta$ with $g(p')=0$, whence $x_0=2$ or $z_0=2$. Each case corresponds to $p'\in\Delta_0$ and $p'\in\{|y|\le 2,|z|\le 2\}\cap S_\lambda$, respectively.

\subsubsection{Proof of Lemma~\ref{travel to the past}}

    Recall $\tilde{z}=xy-z$, so that $P_3=z-\tilde{z}=2z-xy$. Our goal is to show that $\eta$ intersects $\{|\tilde{z}|\le 2\}\cap S_\lambda$. To aid this search, we introduce a constant and a function.
    \begin{itemize}
        \item Let $\psi:=\sinh^{-1}(\lambda/2)$, so that $e^\psi-e^{-\psi}=\lambda$ and $e^\psi+e^{-\psi}=\sqrt{4+\lambda^2}$.
        \item Let $f(x,y,z):=e^\psi\cdot\tilde{z}-e^{-\psi}\cdot z$.
    \end{itemize}

    The function $f$ will be repeatedly evaluated on points with $|x|=2$ or $|y|=2$. For instance, if $x=2$, then we have $z=y\pm\lambda$, thus $\tilde{z}=y\mp\lambda$, yielding
    \[f(2,y,y\pm\lambda)=e^\psi(y\mp\lambda)-e^{-\psi}(y\pm\lambda)=\lambda\cdot(y\mp\sqrt{4+\lambda^2}).\]
    A similar computation applies when $y=-2$. We collect the formulas as follows:
    \begin{align*}
        f(2,y,y\pm\lambda) &= \lambda\cdot(y\mp\sqrt{4+\lambda^2}), \\
        f(x,-2,-x\pm\lambda) &= \lambda\cdot(-x\mp\sqrt{4+\lambda^2}).
    \end{align*}

    By Claim~\ref{lem:f-vanishing} below, it suffices to find a point in $\eta\cap\recurRegion$ where $f$ vanishes.

    \begin{claim}
        \label{lem:f-vanishing}
        If a point $p\in\recurRegion$ satisfies $f(p)=0$, then the point is in $\{|\tilde{z}|\le 2\}\cap S_\lambda$.
    \end{claim}
    \begin{proof}
        \renewcommand\qedsymbol{$\blacksquare$} 
        For any point $(x,y,z)\in S_\lambda$, we have
        \[
            \underbrace{(e^\psi\tilde{z}-e^{-\psi}z)}_{f(x,y,z)}(e^{-\psi}\tilde{z}-e^\psi z)=(x^2-4-\lambda^2)(y^2-4-\lambda^2).
        \]
        If $f(p)=0$, this quantity vanishes as well. Writing $p=(x,y,z)$, suppose $|x|\le 2$. Then,  we must have $|y|=\sqrt{4+\lambda^2}=e^\psi+e^{-\psi}$. Hence, we have
        \begin{align*}
            f(p) &= e^\psi\tilde{z}-e^{-\psi}(xy-\tilde{z}) \\
            &= (e^\psi+e^{-\psi})\tilde{z}-e^{-\psi}xy=|y|\cdot(\tilde{z}-e^{-\psi}x\cdot\mathsf{sgn}(y))=0.
        \end{align*}
        It follows that
        \[
            |\tilde{z}|=e^{-\psi}|x|\le 2e^{-\psi}<2.
        \]
        A similar argument applies if $|y|\le 2$.
    \end{proof}

    Let $p_1=(2,y_1,z_1)\in\eta\cap\INITIALLINE[x]^+$, with $z_1=y_1\pm\lambda$. Up to the sign-change map $\tau_1$~\eqref{e: sign-change 1}, we may assume that $z_1=y_1+\lambda$. Also, as $\eta$ avoids $\Delta_{yz}\subset F_y^{-1}(\outerSpace)$ (see Lemma~\ref{lem:avoided-region-yz}), our $p_1=(2,y_1,z_1)$ cannot have both $|y_1|>2$ and $|z_1|>2$. It follows that $|y_1|\le 2$ or $|z_1|\le 2$. 
  
    We will show that in either case, $f$ vanishes at some point on $\eta\cap \recurRegion$. Before proceeding, we make a few observations to reduce the cases even further. As $|z_1|=|y_1+\lambda|\le 2$ yields $y_1\le 2-\lambda<2$ and $|y_1|\le 2$ yields $y_1\le 2$, we have
    \[f(p_1)=f(2,y_1,y_1+\lambda)=\lambda\cdot(y_1-\sqrt{4+\lambda^2})<0.\]
    Moreover, if $|y_1|>2$, we have $|z_1|\le2$, which yields $y_1<2$ and thus $y_1<-2$ follows. In other words, we are reduced to the cases when exactly $|y_1|\leq 2$ or, $|z_1|\leq 2$ and $y_1<-2$. 

\bigskip
\noindent
\textbf{Case 1.} Suppose that $|y_1|\le2$.

    
    In this case, we have $p_1\in\Delta_0^+$ (indeed, $P_3(p_1)=2\lambda>0$.) Also, $y_1<2$, since if $y_1=2$ then $p_1=(2,2,2+\lambda)\in\outerSpace\subset F_y^{-1}(\outerSpace)$, which contradicts that $p_1\in\eta$. Recall that, by Theorem~\ref{main invariant cones}, the stable cone field on $\Delta_0^+$ given by
    \begin{equation}\label{e: definition of cone field on Delta_0^+}
        \mathrm{int}(\stableCone)\restriction_{\Delta_0^+} = \{dx\cdot dy>0\}.
    \end{equation}
     Parametrize and orient $\eta$ so that $\eta(0)=p_1$, $dx(\eta'(0))>0$, and $dy(\eta'(0))>0$. Then, there is an $\epsilon>0$ such that $\eta(\epsilon)$ is in the interior of 
    \[A=\{x\ge 2,|y|\le 2\}\cap S_\lambda.\]
    
    If $\eta(t)\in\mathrm{int}(A)$ for all $t>0$ (with $\eta(t)$ defined), then $\eta(t)\notin\INITIALLINE[y]^+\cup\INITIALLINE[y]^-$ for all $t\ge\epsilon$, contradicting proactivity. Hence, $\eta$ reaches the boundary $\partial A$ of $A$ in positive time. Rescaling the parameter, we can choose a maximal segment $\eta(t)\colon[0,1]\to A$, entirely within $A$, such that $\eta(0)=p_1$ and $\eta(1)\in\partial A$.

\begin{figure}[htbp]
    \centering
    \begin{tikzpicture}
        \fill (0,.5) circle (.07) node[left] {$p_1$};
        \node[left] at (0,{.5*(.5+2)}) {\rotatebox{0}{$L_1$}};
        \draw (0,2) -- (0,0) -- (4.4,0);
        \draw (6,0) -- ++(0,.5);
        \draw[thick] (1.6,2) to node[above] {$L_3$} (6,2) to node[right] {\rotatebox{0}{$L_4$}} ++(0,-1.5);
        \node[below] at (2.2,0) {$L_6$};
        \draw[blue] (1,2) .. controls (2.5,1) and (3.5,1) .. (5,0);
        \node[blue,above right] at (3,1) {$f=0$};
            \draw[red,fill] (0,2) circle (.1);
            \draw[red,thick] (0,2) to node[above,black] {$L_2$} ++(1.5,0) circle (.1);
            \draw[red,fill] (6,0) circle (.1);
            \draw[red,thick] (6,0) to node[below,black] {$L_5$} ++(-1.5,0) circle (.1);
        \begin{scope}[xshift=7cm,yshift=.5cm]
            \draw[-latex] (0,0) -- (0,1) node[above] {$y$};
        \end{scope}
    \end{tikzpicture}
    \caption{Sketch of $A=\{x\geq 2,|y|\leq 2\}\cap S_\lambda$, based on the cylindrical projection $(x,y,z)\mapsto(\arg(x-\ii z),y)$, with its boundary lines $L_i$, $i=1,\dots, 6$, and the locus $f=0$ indicated. The red boundary lines indicate the intersection with $\outerSpace$. Hollow circles on the boundary are points at infinity that correspond to the limit of $(s,2,s\pm\lambda)$ as $s\to\infty$, etc.} \label{fig:sketch-of-triangle-x-xz}
    \end{figure}
    
    The set $A$ and its boundary are schematically sketched in Figure~\ref{fig:sketch-of-triangle-x-xz}. We emphasize the following facts about the boundary $\partial A$.
    \begin{claim}
    \label{lem:boundary-of-A}
        Consider the following line segments and rays:
        \begin{align*}
            L_1 &= \{(2,s,s+\lambda) : |s|\le 2\}, &
            L_2 &= \{(s,2,s+\lambda) : s\ge 2\}, \\
            L_3 &= \{(s,2,s-\lambda) : s\ge 2\}, &
            L_4 &= \{(2,s,s-\lambda) : |s|\le 2\}, \\
            L_5 &= \{(s,-2,-\lambda-s) : s\ge 2\}, &
            L_6 &= \{(s,-2,\lambda-s) : s\ge 2\}.
        \end{align*}
        Then, $\partial A=\bigcup_{i=1}^6 L_i$, and these boundary lines satisfy the following:
        \begin{enumerate}[(a)]
            \item $f>0$ on $L_3\cup L_4$.
            \item $f<0$ on $L_1\cup L_6$.
            \item $L_2\cup L_5$ is in $\outerSpace\subset F_y^{-1}(\outerSpace)$.
        \end{enumerate}
    \end{claim}
    \begin{proof}
        \renewcommand\qedsymbol{$\blacksquare$} 
        The boundary $\partial A$ consists of parts with $x=2$ (corresponding to $L_1$ and $L_4$) and $|y|=2$ (corresponding to all other $L_i$'s). That $f>0$ on $L_3\cup L_4$ is a simple calculation. For example, on $L_3$, we have
        \[f(s,2,s-\lambda)=\lambda\cdot(s+\sqrt{4+\lambda^2})>0.\]
        Now, that $f<0$ on $L_1\cup L_6$ follows by properties of the sign-change map $\tau_1$~\eqref{e: sign-change 1}. Namely, we have $f\circ\tau_1=-f$ and $\tau_1(L_1\cup L_6)=L_3\cup L_4$. 
        
        Finally, that $L_2\subset\outerSpace$ is clear from the definition of $\outerSpace$~\eqref{outer space definition}. Furthermore, $L_5=\tau_1(L_2)\subset\tau_1(\outerSpace)=\outerSpace$, as needed.
    \end{proof}

    Notice that $dy(\eta'(t))>0$, for all $t\in[0,1]$, because
    \begin{enumerate}[(i)]
        \item the stable cone field on $A\subset\recurRegion^y$ has a boundary $dy=0$, thus $dy(\eta'(t))\neq 0$ for all $t\in[0,1]$, and
        \item $dy(\eta'(0))>0$.
    \end{enumerate}
    Since the $y$-coordinate $y_1$ of $\eta(0)$ lies in $[-2,2)$, the $y$-coordinate of $\eta(1)$ lies in $(-2,2]$. This excludes $L_5$ and $L_6$ as possible locations of $\eta(1)$.

    We show it also excludes $L_1$ and $L_2$. The latter lies in $F_y^{-1}(\outerSpace)$, which $\eta$ avoids. For a contradiction, suppose $\eta(1)\in L_1$. Since $L_1$ is a subset of $\Delta_0^+$, by \eqref{e: definition of cone field on Delta_0^+} and since  $dy(\eta'(1))>0$, we have $dx(\eta'(1))>0$. Hence, the $x$-coordinate of $\eta(t)$ is increasing near $t=1$, so that there exists an $\epsilon'>0$ such that $\eta(1-\epsilon')$ has $x$-coordinate $<2$. This implies $\eta(1-\epsilon')\notin A$, a contradiction.

    We conclude that $\eta(1)\in L_3\cup L_4$, so $f(\eta(1))>0>f(\eta(0))$. Therefore there exists $t_0\in(0,1)$ such that $f(\eta(t_0))=0$, showing the desired vanishing.

\bigskip
\noindent
\textbf{Case 2.} Suppose that $|z_1|\le2$ and $y_1<-2$.

    In that case, we have $p_1=(2,y_1,z_1)$ with $y_1<-2$, so $p_1\in\Delta_y^-$. Recall that, by Theorem~\ref{main invariant cones}(f) (with $\mathsf{sgn}(y)=-1$), the stable cone field on $\Delta_y^-$ appears as
    \[\mathrm{int}(\stableCone)\restriction_{\Delta_y^-}=\{dx\cdot(dx+dz)>0\}.\]
     We parametrize and orient $\eta$ so that $\eta(0)=p_1$ and $dx(\eta'(0))<0$. Then there is an $\epsilon>0$ such that $\eta(\epsilon)$ is in $\mathrm{int}(\Delta_y^-)$.

    If $\eta(t)\in\mathrm{int}(\Delta_y^-)$ for all $t>0$ (with $\eta(t)$ defined), then $\eta(t)\notin\INITIALLINE[x]^+\cup\INITIALLINE[x]^-$ for all $t\ge\epsilon$, contradicting proactivity. Hence $\eta$ reaches the boundary $\partial\Delta_y^-$ in positive time. Rescaling the parameter, we can choose a maximal segment $\eta(t)\colon[0,1]\to\overline{\Delta_y^-}$, entirely within $\overline{\Delta_y^-}$, such that $\eta(0)=p_1$ and $\eta(1)\in\partial\Delta_y^-$.

    \begin{figure}[htbp]
        \centering
        \begin{tikzpicture}[scale=1]
            \begin{scope}
            \foreach \i in {1.6}{ 
            \draw (-2,0) -- ++(0,-\i) -- ({2-\i},-\i);
            \draw (2,0) -- ++(0,\i) -- ({\i-2},\i);
            \draw[blue] ({sqrt(4+(\i)^2)-\i},{sqrt(4+(\i)^2)-\i-2}) -- ({-sqrt(4+(\i)^2)+\i},{-sqrt(4+(\i)^2)+\i+2});
            \node[blue,below left] at (0,0) {$f=0$};
            \draw[fill] (2,{\i/2}) circle (.07) node[right] {$p_1$};
            \node[above] at ({-\i/2},-\i) {$v=-\lambda$};
            \node[above] at ({\i/2},\i) {$v=\lambda$};
            \node[left] at (-2,{-\i/2}) {\rotatebox{90}{$u=-2$}};
            \node[left] at (2,{\i/2}) {\rotatebox{90}{$u=2$}};
            \draw[red,thick] ({2-\i},-\i) 
            to node[right] {$F_y^{-1}(\outerSpace)$} ++(\i,\i);
            \draw[red,thick] ({\i-2},\i) 
            to node[left] {$F_y^{-1}(\outerSpace)$} ++({-\i},{-\i});

            \node[below] at (0,{-\i-.5}) {$\lambda<4$ \textsf{case}};
            }
            \end{scope}


            \foreach \j in {.75}{
            \begin{scope}[xshift=6cm,scale=\j]
            \foreach \i in {4}{ 
            \draw (-2,0) -- ++(0,-\i) -- ({2-\i},-\i);
            \draw (2,0) -- ++(0,\i) -- ({\i-2},\i);
            \draw[blue] ({sqrt(4+(\i)^2)-\i},{sqrt(4+(\i)^2)-\i-2}) -- ({-sqrt(4+(\i)^2)+\i},{-sqrt(4+(\i)^2)+\i+2});
            \node[blue,below left] at (0,0) {$f=0$};
            \draw[fill] (2,{\i/2}) circle ({.07/\j}) node[right] {$p_1$};
            \node[left] at (-2,{-\i/2}) {\rotatebox{90}{$u=-2$}};
            \node[left] at (2,{\i/2}) {\rotatebox{90}{$u=2$}};
            \draw[red,thick] ({2-\i},-\i) 
            to node[right] {$F_y^{-1}(\outerSpace)$} ++(\i,\i);
            \draw[red,thick] ({\i-2},\i) 
            to node[left] {$F_y^{-1}(\outerSpace)$} ++({-\i},{-\i});

            \node[below] at (0,{-\i-.5}) {$\lambda\ge4$ \textsf{case}};
            }
            \end{scope}
            }
        \end{tikzpicture}
        \caption{Sketch of $\overline{\Delta_y^-}$, under the $(u,v)=(x,x+z)$-coordinate, which depends on whether $\lambda<4$ or $\lambda\ge4$. We indicate in red the preimage $F_y^{-1}(\outerSpace)$, in blue the locus $f=0$, and the point $p_1$ as a dot on the right. The two components of $\partial\Delta_y^-\setminus F_y^{-1}(\outerSpace)$, $C_1$ and $C_2$, are respectively the (upper) right and the (lower) left corners.}
        \label{fig:sketch-of-triangle-y}
    \end{figure}

    Let $u=x$ and $v=x+z$. The map $(x,y,z)\in\overline{\Delta_y^-}\mapsto (u,v)\in\mathbb R^2$ is a diffeomorphism onto its image, whose shape and boundary are sketched in Figure~\ref{fig:sketch-of-triangle-y}. The details are stated and proven in the following claim.
    \begin{claim} The following hold:
        \label{lem:Delta-y-minus}
        \begin{enumerate}[(a)]
            \item The map $(x,y,z)\in\overline{\Delta_y^-}\mapsto(u,v)\in\mathbb R^2$ is an orientation-preserving diffeomorphism onto its image, which is given by
            \[\{(u,v)\in\mathbb R^2 : |u|\le 2,|u-v|\le 2,|v|\le\lambda\}.\]
            \item The part of the boundary outside the preimage of the outer space, $\partial\Delta_y^-\setminus F_y^{-1}(\outerSpace)$, is contained in $C_1\cup C_2$ where
            \begin{align*}
                C_1 &= \{u=2\text{ or }v=\lambda\}\cap\partial\Delta_y^-, \\
                C_2 &= \{u=-2\text{ or }v=-\lambda\}\cap\partial\Delta_y^-.
            \end{align*}
            \item We have $f<0$ on $C_1$ and $f>0$ on $C_2$.
        \end{enumerate}
    \end{claim}
    \begin{proof}
    \renewcommand\qedsymbol{$\blacksquare$} 
        (a) First, for $(x,y,z)\in \overline{\Delta_y^-}$, as $y\leq -2$ and $|xz|\le 4$, we have $P_2=2y-xz\le -4+4=0$. From the equation of $S_\lambda$, we have
        \[(2y-xz)^2=4\lambda^2+(4-x^2)(4-z^2)\ge 4\lambda^2>0.\]
        It follows that $P_2<0$ on $\overline{\Delta_y^-}$. 
        On $S_\lambda$, $y$ is a root of the quadratic polynomial
        \[Q(Y)=Y^2-xzY+(x^2+z^2-4-\lambda^2),\]
        and $P_2<0$ means that we are taking the \emph{smaller} root for $y$:
        \[y=\frac{xz-\sqrt{4\lambda^2+(4-x^2)(4-z^2)}}2.\]
        This is smooth on the square $\{|x|\le 2,|z|\le 2\}$ because the radicand is $\ge 4\lambda^2$, showing that the projection $(x,y,z)\mapsto(x,z)$ is a diffeomorphism from 
        \[\{|x|\le 2,|z|\le 2,P_2<0\}\cap S_\lambda\]
        onto the square. It maps onto $\{|u|\le 2,|u-v|\le 2\}$ for the $(u,v)$-coordinate, as a linear change of coordinates of $(x,z)$. The orientation follows from $du\wedge dv=dx\wedge dz=-P_2\cdot\Omega$, which is a positive multiple of $\Omega$.

        For the image, note that $Q$ attains its minimum at $Y=\frac12xz\ge -2$. So the sign of $y+2$ equals that of $Q(-2)=(x+z)^2-\lambda^2=v^2-\lambda^2$, yielding $y<-2$ if and only if $|v|<\lambda$.

        (b) The boundary of $\Delta_y^-$ lies in $\{|u|=2\}\cup\{|v|=\lambda\}\cup\{|u-v|=2\}$. We have defined $C_1$ and $C_2$ so that the $\{|u|=2\}\cup\{|v|=\lambda\}$ part is contained in $C_1\cup C_2$. For other points $p=(x,y,z)\in\partial\Delta_y^-$, with $|u|<2$ and $|v|<\lambda$, we must have $|u-v|=2$.

        The conditions $|u|<2$, $|v|<\lambda$, and $|u-v|=2$ are, respectively, equivalent to $|x|<2$, $y<-2$, and $|z|=2$. We conclude that $p\in\overline{\Delta_{yz}}$, so by Lemma~\ref{lem:avoided-region-yz}, we have $p\in F_y^{-1}(\outerSpace)$.

        (c) By the sign-change map $\tau_2$~\eqref{e: sign-change 2}, it suffices to show $f<0$ on $C_1$. If $p=(x,y,z)\in C_1$ 
        has $u=2$, then $x=2$, and from $P_2(p)<0$ we must have $y-z=-\lambda$. We conclude
        \[f(p)=f(2,y,y+\lambda)=\lambda\cdot(y-\sqrt{4+\lambda^2})<0,\]
        as $y<0$. If $p$ has $v=\lambda$, then we have $x+z=\lambda$ and $y=-2$, so
        \[f(p)=f(x,-2,-x+\lambda)=\lambda\cdot(-x-\sqrt{4+\lambda^2})<0,\]
        as $-x\le 2$.
    \end{proof}

    Because the cone field on $\Delta_y^-$ appears in $(u,v)$-coordinate as
    \[\mathrm{int}(\stableCone)\restriction_{\Delta_y^-}=\{du\cdot dv>0\},\]
    and as $dx(\eta'(0))=du(\eta'(0))<0$, we see that
    \[du(\eta'(t)),dv(\eta'(t))<0\]
    for all $t\in[0,1]$. Moreover, since the $(u,v)$-coordinate of $\eta(0)=p_1$ is $(2,2+y_1+\lambda)$, we see that the $u$-coordinate of $\eta(1)$ must be $<2$ and the $v$-coordinate of $\eta(1)$ must be $<2+y_1+\lambda<\lambda$. In particular, $\eta(1)$ must be in $C_2$. This shows that
    \[f(\eta(0))<0<f(\eta(1))\]
    and thus there exists $t_0\in(0,1)$ such that $f(\eta(t_0))=0$.

\section{Concluding the Proofs}\label{Section: Concluding the Proofs}

We are now ready to prove Theorem~\ref{theorem spectra are diffeomorphic}.
\begin{proof}[Proof of Theorem~\ref{theorem spectra are diffeomorphic}.]
    Let us fix $\lambda>0$ and $\alpha\in(0,1)$ an irrational of, say, type $\mathcal A\subset \mathbb N$. Then, for $R>0$ large enough so that $V:=\overline{B_R(0)}\cap\recurRegion$ satisfies $K(\lambda,\mathcal A)\subset V\subset \recurRegion$, with $K(\lambda,\mathcal A)$ as in Proposition~\ref{Neighborhood choice}, we have
    \begin{equation}\label{e: reduction of bounded orbit set in proof of main theorem}
        \gamma_\lambda(\mathbb R)\cap\Lambda^s_\lambda(\Gauss(\alpha), V)=\gamma_\lambda(\mathbb R)\cap\boundedLocus(\Gauss(\alpha)).
    \end{equation}

    Now, let $p\in \gamma_\lambda(\mathbb R)\cap\Lambda^s_\lambda(\Gauss(\alpha), V)$. Then, by Theorem~\ref{lem:bounded-loci-to-spectra-main}, the $\Gauss(\alpha)$-stable manifold of $p$ intersects $\tau_\lambda'(\mathbb R)$, where $\tau_\lambda'=T_{a_1}\circ\gamma_\lambda$ or $T_{a_1}\circ\gamma_\lambda'$. In either case, by Theorem~\ref{theorem on diffeomorphism construction} and Theorem~\ref{theorem relating spectrum to bounded orbit set}, we have 
    \begin{equation}
        \dim_H^{\mathrm{loc}}\left(\gamma_\lambda(\mathbb R)\cap \Lambda^s_\lambda(\Gauss(\alpha),V),p \right)\leq \dim_H \Sigma_{\lambda,\alpha},
    \end{equation}
    noting that $\tau_\lambda'(\mathbb R)\cap\boundedLocus(\Gauss(\alpha))$ is diffeomorphic to the spectrum $\Sigma_{\lambda,\alpha}$. Now, taking the supremum over $p\in \gamma_\lambda(\mathbb R)\cap \Lambda^s_\lambda(\Gauss(\alpha), V)$ and using \eqref{eqn:stable-set-description-of-spectrum}, we have
    \begin{align}
        \dim_H\Sigma_{\lambda,\Gauss(\alpha)}&=\dim_H\left(\gamma_\lambda(\mathbb R)\cap \Lambda^s_\lambda(\Gauss(\alpha),V)\right) \nonumber\\
        &=\sup_{p} \left\{\dim_H^{\mathrm{loc}}\left(\gamma_\lambda(\mathbb R)\cap \Lambda^s_\lambda(\Gauss(\alpha),V),p \right)\right\} \nonumber\\
        &\leq \dim_H \Sigma_{\lambda, \alpha}.
    \end{align}
    The reverse inequality is obtained in a completely analogous way. Namely, if $p\in T_{a_1}\left(\gamma_\lambda(\mathbb R)\right)\cap \Lambda^s_\lambda \left(\Gauss(\alpha), V\right)$, then again by Theorem \ref{lem:bounded-loci-to-spectra-main}, the $\Gauss(\alpha)$-stable manifold of $p$ intersects $\tau''_\lambda(\mathbb R)$, where $\tau''_\lambda=\gamma_{\lambda}$ or $\gamma_\lambda'$. An analogous application of Theorem \ref{theorem on diffeomorphism construction} and \eqref{eqn:stable-set-description-of-spectrum-gauss} yields 
    \begin{align*}
        \dim_H \Sigma_{\lambda,\alpha}&=\dim_H\left( T_{a_1}\left(\gamma_\lambda(\mathbb R)\right)\cap \Lambda^s_\lambda \left(\Gauss(\alpha), V\right) \right) \\
        &\leq \dim_H\Sigma_{\lambda, \Gauss(\alpha)}.
        \qedhere
    \end{align*}    
\end{proof}

From a combination of results \cite[Theorem 1]{BIT1991} and \cite[Theorem~2.1(b) and Lemma~3.1]{MM1997}, we have
\begin{proposition}
    For each $\lambda>0$ and any set $Y\subset (0,1)\setminus \mathbb Q$ equipped with the subspace topology, the map 
    \begin{equation}
        \alpha\in Y\mapsto \dim_H\Sigma_{\lambda,\alpha}\in[0,1]
    \end{equation}
    is Borel measurable.
\end{proposition}

This proposition allows us to derive Theorem~\ref{theorem almost sure constancy}. 

\begin{proof}[Proof of Theorem~\ref{theorem almost sure constancy}.]
    From the previous proposition, we have that the map 
    \begin{equation}
        \alpha\in Y_{\mathcal A}\mapsto \dim_H\Sigma_{\lambda,\alpha}\in[0,1]
    \end{equation}
    is a $\Gauss\restriction_{Y_{\mathcal A}}$-invariant Borel measurable function. By ergodicity of $\mu$ and Theorem~\ref{theorem spectra are diffeomorphic}, this map must be constant for $\mu$-almost every $\alpha\in Y_{\mathcal A}$.
\end{proof}
\appendix 

\section{General Cone Field Theory}\label{General Cone Field Theory}

This appendix is dedicated to providing technical results from the theory of cone fields. We recall the definitions provided in Subsection~\ref{ss:Cone Field Definition Subsection}. 

The statements below are provided for families of maps, since this is the context that is needed for our arguments. We refer the reader to~\cite[\S{2.2}]{BC2015} and~\cite[\S{3}]{BG2009} for analogous versions of these statements for single maps and matrix cocycles.

We first give some notation that will be used throughout both appendices, concerning compositions of maps. Namely, given a sequence of maps $(f_n)$, $f_n:X\rightarrow X$ defined over some set $X$, we define 
\begin{equation}
    f_{[i:j]} := \begin{cases}
        f_{i}\circ f_{i+1}\circ\cdots \circ f_{j} & i\leq j, \\
        f_{i}\circ f_{i-1}\circ\cdots \circ f_j & i\geq j
    \end{cases}.
\end{equation}
To deal with inverse maps, we will define 
\begin{equation}
    \left(f^{-1}\right)_{[i:j]}:=f_{i}^{-1}\circ\cdots \circ f_j^{-1},
\end{equation}
and $f^{-1}_{[i:j]}:=\left( f_{[i:j]} \right)^{-1}$ to be the inverse of the map $f_{[i:j]}$, so that they are related by 
\begin{equation}
    \left(f^{-1}\right)_{[i:j]}=f^{-1}_{[j:i]}.
\end{equation}

\subsection{Cross Ratios and the Hilbert Metric}

Given a cone $C\subset\mathbb R^d$, we will define the \emph{Hilbert metric} $d_C$ on $C$ as follows:

For any two vectors $v,w\in C$, the line through these vectors intersects the boundary of $C$ at vectors $a, b\in \partial C$, with $a$ being closer to $v$ than $w$. Let $\overline{av}$ be the length of the line segment with ends at $a$ and $v$, and similarly for $\overline{bw}$, etc. Define 
$$d_C(v,w):=\log[v,w; a, b  ]=\log\frac{\overline{bv}\cdot\overline{aw}}{\overline{bw}\cdot\overline{av}}.$$

If we projectivize $C$, denoted by $\mathbb{P}(C)\subset\mathbb{P}(\mathbb{R}^d)$, then $(\mathbb{P}(C),d_C)$ is a complete metric space if $C=\overline{\mathrm{int}(C)}$. We say such $C$ is a \emph{regular cone}.

Let $P\colon\mathbb{R}^d\to\mathbb{R}^d$ be a linear transformation that sends a regular cone $C_0$ into $C$. The \emph{norm} of $P$ relative to $(C_0,C)$ is defined by
\[N(P;C_0,C):=\sup\left\{\frac{d_C(P(v),P(w))}{d_{C_0}(v,w)} : \ \begin{array}{l} v,w\in C_0 \\ d_{C_0}(v,w)\text{ is defined}\end{array}\right\}.\]
\begin{lemma}
\label{hilbert metric comparison}
Suppose $P(C_0)\subset C$ has a finite diameter $\Delta$ with respect to $d_C$. Then we have
\[N(P;C_0,C)\leq\tanh\frac\Delta4<1.\]
\end{lemma}

\iftrue
This is essentially~\cite[\S{4}, Lemma~1]{B1957}, but engineered to deal with distinct cones. In applications to study cone fields $C$ with a contraction $f_\ast C\subset\mathrm{int}(C)$, the following version will be used.
\else
\begin{proof} Let $v,w\in C_0$ be any distinct points that lies on the line segment by $a,b\in\partial C_0$. Now the line segment passing $P(a)$ and $P(b)$ should lie on that by $a',b'\in\partial C$. Let $L_1\colon\mathrm{span}\{v,w\}\to\mathbb{R}^2$ and $L_2\colon\mathrm{span}\{P(v),P(w)\}\to\mathbb{R}^2$ be linear change of coordinates such that $L_1(a)=(1,0)$, $L_1(b)=(0,1)$, $L_2(a')=(1,0)$, and $L_2(b')=(0,1)$. Then the vectors $L_1(v)$, $L_1(w)$, $L_2(P(v))$, $L_2(P(w))$ all lie on the first quadrant, denoted by $Q_1$. Then $L_2PL_1^{-1}\colon\mathbb{R}^2\to\mathbb{R}^2$ is a linear map that sends $Q_1$ into $Q_1$, of Hilbert diameter $\leq\Delta$:
\[L_2PL_1^{-1}(Q_1)=L_2P(C_0\cap\mathrm{span}\{v,w\})\subset L_2(C\cap\mathrm{span}\{P(v),P(w)\})=Q_1.\]
Then we have
\[\frac{d_C(P(v),P(w))}{d_{C_0}(v,w)}=\frac{d_{Q_1}(L_2PL_1^{-1}(v),L_2PL_1^{-1}(w))}{d_{Q_1}(L_1(v),L_1(w))}\leq N(L_2PL_1^{-1};Q_1,Q_1)\leq\tanh\frac\Delta4,\]
where the last inequality is by~\cite[\S{4}, Lemma~1]{B1957}.
\end{proof}
In applications to study cone fields $C$ with a contraction $f_\ast C\subset\mathrm{int}(C)$, the following version will be used.
\fi

\begin{appendixcorollary}
\label{hilbert metric comparison-2}
    Suppose $f$ contracts the cone field $C$. Let $\Delta<\infty$ be such that the diameter of $f_\ast C$ by $d_C$ is at most $\Delta$. Then for any $v,w\in f_\ast C$ such that $d_{C}(v,w)$ is defined, we have
    \[d_C(v,w)\leq\tanh\left(\frac\Delta4\right)\cdot d_{f_\ast C}(v,w).\]
    Furthermore, for another diffeomorphism $g$ from the domain of $f_\ast C$, we have $d_{g_\ast C}(v,w)\leq\left(\tanh\frac\Delta4\right)\cdot d_{(gf)_\ast C}(v,w)$, whenever $d_{(gf)_\ast C}(v,w)$ is defined.
\end{appendixcorollary}
\begin{proof}
    Fix a point $x$ where $C(x)$ and $C(f^{-1}(x))$ are both defined. Invoke Lemma~\ref{hilbert metric comparison} for $(P,C_0,C)=(Df,C(f^{-1}(x)),C(x))$, to have
    \[d_C(Df(v'),Df(w'))\leq \tanh\left(\frac\Delta4\right)\cdot d_{C_0}(v',w'),\]
    whenever $v',w'\in C_0$ and $d_{C_0}(v',w')$ is defined. Given $v,w\in f_\ast C$ with $d_C(v,w)$ defined, set $v'=Df^{-1}(v)$, $w'=Df^{-1}(w)$, and observe that $d_{C_0}(v',w')=d_{f_\ast C}(v,w)$.
\end{proof}

\subsection{Contracted Cone Fields}

Let $M$ be a smooth $k$-dimensional Riemannian manifold, and suppose that $\mathcal F\subset \text{Diff}^1(U,M)$ is a family of mappings. 


The set $U\cap\bigcap_{i=1}^n(f_{1}\circ\cdots\circ f_i)(U)$ coincides with the set of points $x\in U$ such that, given a cone field $C$ on $U$, the pushforwards $(f_1)_\ast C$, $(f_1\circ f_2)_\ast C$, \ldots, $(f_1\circ\cdots\circ f_n)_\ast C$ are all defined. If we have $(f_i)_\ast C\subset C$ for all $i=1,2,3,\ldots$, we then have a chain of cone fields
\[C\supset(f_1)_\ast C\supset (f_1\circ f_2)_\ast C\supset\cdots\supset(f_1\circ\cdots\circ f_n)_\ast C,\]
wherever the cone fields are defined.

For a detailed analysis on cones, we establish a term and a notation here: for two cones $C_1,C_2$, we say $C_1$ is a \emph{$\beta$-subcone} of $C_2$ if $C_1$ is a strict subcone of $C_2$ and the boundary of $C_2$ has the angle $\geq\beta$ from vectors in $C_1$. Moving forward, we will denote this relation by
\begin{equation}
    C_1\subset_\beta C_2.
\end{equation}

\begin{lemma}\label{appendix intersection of cone lemma}
    Let $U\Subset M$ be a relatively compact open subset, $C$ be a continuous cone field over $\overline{U}$, and $\mathcal{F}\subset\mathrm{Diff}^1(U,M)$ be a set of diffeomorphisms that eventually uniformly contract $C$. Then, for any sequence $\overline{f}=(f_n)$, $f_n\in\mathcal{F}$, we have that
    \begin{align}
        E\left(\overline f, x\right)&:=\bigcap_{n=1}^{\infty} D_{f_{[1:n]}^{-1}(x)}f_{[1:n]}\left( C\left(f_{[1:n]}^{-1}(x)\right)\right) \label{eqn:stable-direction}\\
        &= \bigcap_{n=1}^\infty\left(f_{[1:n]}\right)_\ast C(x) \nonumber
    \end{align}
    is a $d$-dimensional vector space contained in $T_xM$, for all $x\in \Lambda\left(\overline f,U\right):=U\cap\bigcap_{n=1}^{\infty}f_{[1:n]}(U)$. Moreover, $E\left(\overline f, x\right)$ varies continuously in $x\in \Lambda\left(\overline f,U\right)$.
\end{lemma}

\begin{proof}
\renewcommand{\multicomposition}[3][\overline{f}]{f_{[{#2}:{#3}]}}
From the relative compactness of $U$, there is $\Delta<\infty$ that is an upper bound on the set of $d_C$-diameters of $\beta$-subcones of $C$ over $U$.

We first extract some quantities coming from the eventual uniform contraction. Let $n_0\geq 1$ be such that, whenever $n\geq n_0$, if $\overline f\in \mathcal{F}^{\mathbb N}$ and $x\in U\cap\bigcap_{i=1}^n(f_{[1:i]})(U)$ then the image cone field satisfies the relation $(f_1\cdots f_n)_\ast C\subset_\beta C$.

We show that $E\left(\overline{f}, x\right)$ is a vector space. To ease notation, we will set
\begin{equation}
    C^n(x):= \left(\left(\multicomposition[\overline{f}]{1}{n}\right)_\ast C\right)(x)=D_{(f_{[1:n]})^{-1}(x)}f_{[1:n]}\left( C\left((f_{[1:n]})^{-1}(x)\right)\right),
\end{equation}
and $E(x):=E\left(\overline{f}, x\right)=\bigcap_{n=1}^\infty C^n(x)$.

For the sake of a contradiction, suppose that $E$ is not a vector space. Then, there are vectors $v, w\in E$ such that the plane $P:=\text{span}\{v,w\}$ is not contained in $E$. Then, there are two non-parallel vectors $a,b \in \partial \left(E\cap P\right)$. Moreover, we can find sequences $a_n, b_n\in \partial C^n(x)$ such that $a_n\rightarrow a$ and $b_n\rightarrow b$. Observe that the quantity
\begin{align*}
    &\log[a_{n+n_0},b_{n+n_0};a_n,b_n]\\
    &= \log\left[D(\multicomposition[\overline{f}]{1}{n})^{-1}(a_{n+n_0}),D(\multicomposition[\overline{f}]{1}{n})^{-1}(b_{n+n_0});D(\multicomposition[\overline{f}]{1}{n})^{-1}(a_n),D(\multicomposition[\overline{f}]{1}{n})^{-1}(b_n)\right]
\end{align*}
is bounded above by the $d_C$-diameter of the cone $((\multicomposition[\overline{f}]{n+1}{n+n_0})_\ast C)((\multicomposition[\overline{f}]{1}{n})^{-1}(x))$, which is a $\beta$-subcone of $C\left((f_{[1:n]})^{-1}(x)\right)$.  Since all such diameters are bounded above by $\Delta$, this contradicts that $[a_{n+{n_0}},b_{n+{n_0}};a_n,b_n]\to[a,b;a,b]=\infty$.

We now argue that $E(x)$ has dimension $d$. Since there is a $(k-d)$-dimensional space transverse to $C(x)$, we have $\dim E(x)\leq d$. Meanwhile, let $\mathrm{Gr}_d(C^n(x))$ be the set of $d$-dimensional subspaces in $C^n(x)$. Fix a number $0\leq r\leq n_0-1$. Along the sequence $(qn_0+r)_{q=1}^\infty$, the sets $\mathrm{Gr}_d(C^{qn_0+r}(x))$ form nested compact subsets of $\mathrm{Gr}_d(T_xM)$, whose total intersection must be nonempty. Moreover, we have
\[\bigcap_{q=1}^\infty\mathrm{Gr}_d(C^{qn_0+r}(x))\subset\bigcap_{q=2}^\infty\mathrm{Gr}_d(C^{(q-1)n_0}(x)),\]
and it follows that 
\[\bigcap_{q=1}^\infty\mathrm{Gr}_d(C^{qn_0}(x))=\bigcap_{n=1}^\infty\mathrm{Gr}_d(C^n(x))=\mathrm{Gr}_d(E(x)),\]
the space of $d$-dimensional subspaces of $E(x)$, which is nonempty. We conclude $\dim E(x)\geq d$, whence $\dim E(x)=d$ and the intersection is a singleton $\{E(x)\}$.

On the Grassmannian $\mathrm{Gr}_d(T_xM)$, assign a metric from the Riemannian metric on $T_xM$. Then we can (continuously) measure the diameter $\mathfrak{D}_{qn_0}(x)$ of $\mathrm{Gr}_d(C^{qn_0}(x))$, for $q\geq 1$ and $x\in U\cap\bigcap_{i=1}^{qn_0}(f_{[1:i]})(U)$. Let $\Delta_{qn_0}(x)$ be the $d_{C(x)}$-diameter of $C^{qn_0}(x)$.

For any compact $K\subset U$, there is a constant $c_0=c_0(\beta,d,K)>0$ such that
\begin{equation}
\label{eqn:grassmannian-diameter}
\mathfrak{D}_{qn_0}(x)\leq c_0\cdot\Delta_{qn_0}(x)
\end{equation}
for all $x\in K$ where $C^{qn_0}(x)$ is well-defined. 
Fix a field of $(k-d)$-dimensional subspaces $\Xi$ on $K$ that is transverse to the cone field $C$. For any two $d$-dimensional subspaces $E,E'\subset C^{qn_0}(x)$, let $\pi\colon E'\to E$ be a linear isomorphism such that $\mathrm{im}(\pi-1)\subset\Xi(x)$. Since any two vectors in $C^{qn_0}(x)$ and $\Xi(x)$ form an angle $\geq\beta$, there is a $c_1=c_1(\beta,d,K)\geq 1$ such that $c_1^{-1}\|u\|\leq\|\pi(u)\|\leq c_1\|u\|$ for all $u\in E'$. For vectors $u,v\in C^{n_0}(x)$ of norms within $[c_1^{-1},c_1]$ and $u-v\notin C(x)$, we have the estimate $|u-v|\leq c_2 d_{C(x)}(u,v)$. These suffice to conclude that, given an orthonormal basis $\{u_1,\ldots,u_d\}$ of $E'$, we have $d_{\mathrm{Gr}_d}(E,E')\leq c_3\sum_{i=1}^dd_{C(x)}(u_i,\pi(u_i))\leq c_3d\cdot \Delta_{qn_0}(x)$.

Next, we show the estimate
\begin{equation}
\label{eqn:hilbert-diameter}
    \Delta_{qn_0}(x)\leq \Delta\cdot\left(\tanh\frac{\Delta}4\right)^{q-1}.
\end{equation}
Let $\delta=\tanh\frac\Delta4$. Fix $v,w\in C^{qn_0}(x)$, which are in $C^{jn_0}(x)$ for all $1\leq j\leq q$. As the $d_{C^{jn_0}(x)}$-diameter of $C^{(j+1)n_0}(x)$ is bounded above by $\Delta$, by Corollary~\ref{hilbert metric comparison-2}, we have
\[d_{C(x)}(v,w) \leq \delta\cdot d_{C^{n_0}(x)}(v,w)\leq \cdots \leq \delta^{q-1}\cdot d_{C^{(q-1)n_0}(x)}(v,w)\leq\delta^{q-1}\cdot\Delta.\]
(All but the last inequality follow from the corollary.)

Combining \eqref{eqn:grassmannian-diameter} and \eqref{eqn:hilbert-diameter}, we see that $\mathfrak{D}_{qn_0}(x)$ converges to zero exponentially fast, locally uniformly. So any (local) continuous choice $E_{qn_0}$ of $d$-subspaces in $C^{qn_0}$ becomes a uniformly Cauchy sequence. As any such sequence must converge to $E=E(x)$, this implies the desired continuity.
\end{proof}

\subsection{Uniform Expansion of Vectors for Volume-Preserving Maps}

For this subsection, we suppose $\dim M=2$, and that $\mathcal{F}$ is a collection of volume-preserving diffeomorphisms on $M$ that eventually uniformly contract a cone field $C$ over a relatively compact open subset $U\Subset M$, while $C$ itself is defined on a neighborhood of $\overline{U}$.

Let $n_0\geq 1$ and $\beta>0$ be the number and the angle that describe eventual contraction of $C$ by $\mathcal{F}$. That is, for any $n\ge n_0$ and any $f_1,\ldots,f_n\in\mathcal{F}$, we have that $(f_{[1:n]})_\ast C$ is a $\beta$-subcone of $C$.

By the two-dimensional geometry, for $\beta>0$ sufficiently small, there is a unique cone $C^\beta(x)\subset C(x)$ such that $C'\subset_\beta C(x)$ if and only if $C'\subset C^\beta(x)$. We call $C^\beta (x)$ the \emph{maximal $\beta$-subcone} of $C(x)$. 

\begin{lemma}
    \label{uniformly expanding: preliminary}
    As above, if $\Delta$ is the diameter of $C^\beta\subset C$ by the Hilbert metric on $C$, then there exists a constant $c_0=c_0(\beta,C,U)>0$ such that, for any sequence $\overline{f}=(f_i)_{i=1}^\infty$ in $\mathcal{F}$, for any $n\geq n_0$, any point $x\in U\cap\bigcap_{i=1}^n(f_{[i:n]})^{-1}(U)$, and any nonzero vector $u\in C^\beta(x)$, we have
    \begin{equation}
       \|D_xf_{[1:n]}u\|\geq c_0^{-1}\left(\tanh\frac\Delta4\right)^{-\frac{n}{2n_0}}\|u\|.
   \end{equation}
\end{lemma}

\begin{proof} Let $y=f_{[1:n]}(x)\in U\cap\bigcap_{i=1}^nf_{[1:i]}(U)$. It suffices to instead prove 
   \begin{equation}
\|D_yf_{[1:n]}^{-1}(v)\|\leq c_0\left(\tanh\frac\Delta4\right)^{\frac{n}{2n_0}}\|v\|,
   \end{equation}
   for some $c_0>0$, where $v=D_xf_{[1:n]}u\in((f_{[1:n]})_\ast C^\beta)(y)$.
   
\renewcommand{\bldx}{y}
   
    We let $g$ be the Riemannian metric on $M$ and let $\Omega$ be its volume form. Given a cone field $C$ (following~\cite[\S{2.2}]{CP2015}), we can associate to it a nondegenerate quadratic form $Q$ such that $v\in C(\bldx)$ if $Q_{\bldx}(v)\geq 0$. This quadratic form can be normalized to yield a canonical form $g^C$, called the \emph{cross-ratio form}, that verifies the following properties:
    \begin{itemize}
        \item Locally, the form appears as a product of 1-forms: $g^C=\alpha\cdot\beta$, with $\alpha\wedge\beta=\Omega$.
        \item If $f\colon U\to M$ is volume-preserving, then the cross-ratio form of the image cone field $f_\ast C$ satisfies $g^{f_\ast C}=f_\ast g^C$.
    \end{itemize}
    
    \begin{claim}
        If two cone fields $C_1$ and $C$ have a strict inclusion $C_1\Subset C$ on their common domain, and if the $d_C$-diameter of $C_1$ is bounded above by $\Delta$, then we have
        \[\frac{g^{C_1}(v)}{g^C(v)}\leq\tanh\frac{\Delta}4,\]
        if $v\in\mathrm{int}(C)$.
    \end{claim}
    \begin{proof}
    \renewcommand\qedsymbol{$\blacksquare$} 
    \renewcommand\bldx{x}
    It suffices to show this claim at a point $\bldx$ in the common domain. This gives us an advantage to freely choose coordinates $(x_1,x_2)$ at $\bldx$ so that $\Omega=dx_1\wedge dx_2$ at $\bldx$ and the larger cone, $C(\bldx)$, appears as the 1st and 3rd quadrants of the $x_1x_2$-plane, so that
    \[g^C_{\bldx}=dx_1\cdot dx_2.\]

    Geometrically, the cone $C_1(\bldx)$ then appears as lines of positive slopes $m$, lying on a compact interval $m\in[a,b]\subset(0,\infty)$. 

 To build a cross-ratio form out of this data, consider the 1-forms
    \begin{align*}
        \alpha &= \frac{b\,dx_1-dx_2}{b-a}, &
        \beta &= dx_2-a\,dx_1.
    \end{align*}
    Then, we have 
    \begin{itemize}
        \item The kernels of $\alpha$, $\beta$ are, respectively, the lines of slopes $b$, $a$
        \item For a vector $v\in\mathbb R^2$, if $\alpha(v)\cdot\beta(v)\ge0$ then the  slope of the line spanned by $v$ is between $a$ and $b$
        \item A computation gives $\alpha\wedge\beta=dx_1\wedge dx_2=\Omega$
    \end{itemize}
    Then, the cross-ratio form of interest has the form
    \[g^{C_1}_x=\alpha\cdot\beta=\frac{(b\,dx_1-dx_2)\cdot(dx_2-a\,dx_1)}{b-a}.\]

Fix $v\in\mathrm{int}(C(\bldx))$, with coordinates $v=(v_1,v_2)$ with respect to $(x_1,x_2)$. Then, the Cauchy--Schwarz inequality and the fact that $g^C_{\bldx}(v)=v_1v_2>0$ give
    \begin{align*}
        \frac{g^{C_1}_{\bldx}(v)}{g^C_{\bldx}(v)} &= \frac{(bv_1-v_2)(v_2-av_1)}{(b-a)\cdot v_1v_2} = \frac{-(abv_1^2+v_2^2)+(b+a)v_1v_2}{(b-a)v_1v_2} \\
        &\le\frac{-2\sqrt{ab}\cdot v_1v_2}{(b-a)v_1v_2}+\frac{b+a}{b-a}=\frac{b+a-2\sqrt{ab}}{b-a}=\frac{\sqrt{b}-\sqrt{a}}{\sqrt{b}+\sqrt{a}}.
    \end{align*}
    
    The fact that $C_1$ is given by the interval of slopes $m\in[a,b]$, yields the following Hilbert metric: for any $v,w\in\partial C_1$ with distinct slopes, we have
    \[d_C(v,w)=\log(b/a).\]
    In particular, we have $\log(b/a)\le\Delta$. Then we conclude that, for any $v\in\mathrm{int}(C(x))$,
    \[\frac{g^{C_1}_{\bldx}(v)}{g^C_{\bldx}(v)}\le\frac{\sqrt{b}-\sqrt{a}}{\sqrt{b}+\sqrt{a}}=\tanh\left(\frac{\log(b/a)}4\right)\leq\tanh\frac\Delta4.\qedhere\]
    \end{proof}

    For unit vectors in $\mathrm{int}(C)$, the form $g^C$ evaluates to a positive number. If we restrict to unit vectors in the maximal $\beta$-subcone $C^\beta$, then these values are in $[c_1^{-1},c_1]$ for some constant $c_1=c_1(\bldx,\beta)\geq 1$, whenever $\bldx\in U$. This observation yields
    \begin{equation}
    \label{cross-ratio metric vs riemannian metric}
    c_1^{-1}\cdot g(v)\leq g^C(v)\leq c_1\cdot g(v),
    \end{equation}
    for all $v\in C^\beta(\bldx)$. By relative compactness of $U$, we may let $c_1$ be independent of $\bldx$.

    When $1\leq i\leq j$, because $(f_{[i:j]})_\ast C\subset C^\beta$ whenever $j-i+1\geq n_0$ and $f_{[i:j]}$ is volume-preserving, the assumption on $\Delta$ and the claim above yield that
    \begin{equation}
    \label{cross-ratio metric under dynamics}
        0\leq \frac{(f_{[i:j]})_\ast g^C(v)}{g^C(v)}=\frac{g^C(D_{\bldx}f_{[i:j]}^{-1}(v))}{g^C(v)}\leq\tanh\frac{\Delta}{4}
    \end{equation}
    for all $v\in((f_{[i:j]})_\ast C)(\bldx)$, $\bldx\in U\cap f_{[i:j]}(U)$.
    That is, for a vector $v$ in the cone field $C$ and an iterate $f_{[i:j]}$ of length $j-i+1\ge n_0$, if the preimage $Df_{[i:j]}^{-1}(v)$ is still in the cone field, then the cross-ratio metric reduces the length of the preimage $Df_{[i:j]}^{-1}(v)$ by $\tanh(\Delta/4)<1$. 
    
    Iterating this reduction, we have the following: for any $n$-many maps $f_1,\dots,f_n\in\mathcal F$, with $n\ge n_0$, we can segment $f_{[1:n]}=f_1\circ\cdots\circ f_n$ into $\lfloor n/n_0\rfloor$ composition blocks with no less than $n_0$-many maps in the compositions. Thus, for any $v\in((f_{[1:n]})_\ast C^\beta)(y)$, the preimages by the segments are still in $C$, and hence
    \[\frac{g^C(Df_{[1:n]}^{-1}(v))}{g^C(v)}\le\left(\tanh\frac\Delta4\right)^{(n/n_0)-1}.\]
    Next, the basepoints of $v$ and $Df_{[1:n]}^{-1}(v)$ are in $U$, and these vectors are in $C^\beta$. The estimate \eqref{cross-ratio metric vs riemannian metric} thus applies to yield
    \[\frac{g(Df_{[1:n]}^{-1}(v))}{g(v)}\le c_1^2\left(\tanh\frac\Delta4\right)^{(n/n_0)-1}.\]
    Taking the square root and setting $c_0=c_1(\tanh(\frac14\Delta))^{-1/2}$ gives the result.
\end{proof}

\subsection{Lifted Dynamics in the Grassmannian Bundle of a Surface}\label{ss: Lifted Dynamics in the Grassmannian Bundle of a Surface}

In this section, we verify some technical results concerning the dynamics of a family of maps contracting a one-dimensional cone field, when lifted to the one-Grassmannian bundle. 

Suppose that $M$ is a smooth Riemannian surface and that $C$ is a cone field defined over an open set $U\subset M$, for which $\overline U$ is compact. Suppose that $\mathcal F\subset \mathrm{Diff}^2\left(U,M\right)$ is a \underline{finite} collection of diffeomorphisms for which $\mathcal F^{-1}$ satisfies a common cone condition with respect to $C$.

Let $G:=\mathrm{Gr}_1(TM)$ be the one-Grassmannian bundle over $M$ with the projection map $\PROJECTION:\mathrm{Gr}_1(TM)\rightarrow M,$ and let $\hat U\subset G$ be the set of one-dimensional vector spaces contained in a cone of $C$. 
For each $f\in\mathcal F$, let $\hat f: G\rightarrow G$ denote the induced action of $Df$ on $G$, which is a $C^1$ diffeomorphism since $f$ is $C^2$. 

One can decompose $TG:=\HORIZONTAL\oplus\VERTICAL$ where $\VERTICAL$ is the bundle of vectors tangent to the fibers of $G$, and $\HORIZONTAL$ is a two-dimensional $\VERTICAL$-transverse bundle, so that the splitting is smooth. Then, the map $D\PROJECTION$ induces an isomorphism $D\PROJECTION\restriction_{\HORIZONTAL}: \HORIZONTAL\rightarrow TM$, while $D\PROJECTION$ annihilates $\VERTICAL$. We consider the metric $|{}\cdot{}|$ on $TM$, coming from the Riemannian metric on $M$, and define  a metric on $\HORIZONTAL$ via $\|{}\cdot{}\|_\HORIZONTAL:=|D\PROJECTION({}\cdot{})|$. If $\|{}\cdot{}\|_\VERTICAL$ is the standard metric on the bundle $\VERTICAL$, we define the metric $\|{}\cdot{}\|$ on $TG$ via $\|{}\cdot{}\|:=\sqrt{\|{}\cdot{}\|_\HORIZONTAL^2+\|{}\cdot{}\|_\VERTICAL^2}.$

Notice that $\hat f$ covers the map $f$, so in particular, 
\begin{equation}\label{comparison of projection}
    D\PROJECTION\circ D\hat f=Df\circ D\PROJECTION.
\end{equation}

Below, if $f=f_{[i:j]}=f_i\circ\cdots\circ f_j$, then we denote by $\hat{f}$ the lifted composition $\hat f_{[i:j]}:=\hat{f}_i\circ\cdots\circ\hat{f}_j$. We also recall the \emph{conorm} of a transformation $A$ given by $m(A):=\inf_{v\colon\|v\|=1}\|Av\|$, and note that when $A$ is invertible,
\begin{equation}\label{e: inverse of a conorm}
    m(A)=\left\|A^{-1}\right\|^{-1}.
\end{equation}

\subsubsection{Cone Fields in the Grassmannian}
With this construction, it follows that $\hat f$ contracts the fibers, and the contraction rate can be estimated as follows.
\begin{lemma}\label{appendix fiber contraction}

There are $c>0$ and $\mu>1$ such that for any $n$-many maps $f_1,\dots,f_n\in\mathcal F$, any $x\in U\cap\bigcap_{i=1}^nf_{[1:i]}(U)$, with $y=f_{[1:n]}^{-1}(x)$, and any $L\in \PROJECTION^{-1}(y)\cap \hat U$, we have
\begin{equation}
\left\| D_L\hat f_{[1:n]}\restriction_{T\PROJECTION^{-1}(y)}\right\|\cdot \left|D_{x}f_{[1:n]}^{-1}\right|\leq c\mu^{-n}.
\end{equation}  
\end{lemma}

\begin{proof}[Sketch of Proof]
    First, through an analogous estimate as in~\cite[Proposition~2.11]{BC2015}, there is a $c_1>0$ so that
\begin{equation}\label{e: comparison to domination in proof of fiber contraction in Grassmannian}
    \left\|D_L\hat f_{[1:n]}\hat w \right\| \leq c_1 \frac{\left|D_yf_{[1:n]}u  \right|}{\left| D_yf_{[1:n]}v\right|}
\end{equation}
for any $n\in\mathbb N$, any $n$-many maps $f_1,\cdots, f_n\in \mathcal F$, any $L\in\hat U\cap\bigcap_{i=1}^n\hat f_{[i:n]}^{-1}(\hat U)$, any unit vector $\hat w$ tangent to the fiber $\PROJECTION^{-1}(y)$ with $y=\PROJECTION(L)$, and any unit vectors $u$ and $v$ such that $v\in C(y)$ and $D_yf_{[1:n]}u\not\in C(f_{[1:n]}(y))$. Moreover, the upper-bound in the inequality is eventually contracting from the cone conditions.

Also, due to the one-dimensionality of the cone field $C$, the cone field $C^*$ is \emph{bunched} with respect to $\mathcal F^{-1}$ (motivated by~\cite[Definition~2.13]{BC2015}). That is, there are $c_2>0$ and $\mu>1$ so that
\begin{equation}\label{e: bunching in proof of fiber contraction for Grassmannian (old)}
  \left|  D_x \left(f^{-1}\right)_{[n:1]} w \right|\leq c_2\mu ^{-n} \frac{\left|  D_x  \left(f^{-1}\right)_{[n:1]}u \right|}{\left|  D_x  \left(f^{-1}\right)_{[n:1]}v \right|}
\end{equation}

for any $n\geq 0$, any $n$-many maps $f_1,\dots, f_n\in \mathcal F$, any $x\in U\cap \bigcap_{i=1}^n f_{[1:i]}(U)$, and any unit vectors $u,v, w$ such that $u, v\in C^*(x)$ and $D\left(f^{-1}\right)_{[n:1]}w\not\in C^*\left(\left(f^{-1}\right)_{[n:1]}(x)\right)$.
Consequentially, using (\ref{e: inverse of a conorm}), we have
\begin{equation}\label{e: bunching in proof of fiber contraction for Grassmannian}
    \frac{\left| D_y f \restriction_{Df^{-1}\left(C^*(f(y))\right)} \right|}{m\left(D_y f\restriction_{C(y)}\right)\cdot m\left(D_yf\restriction_{Df^{-1}\left(C^*(f(y)) \right)}  \right)}\leq c_2\mu^{-n},
\end{equation}
where $f=f_{[1:n]}$ and $y=f^{-1}(x)$. We refer to~\cite[Remark~2.14]{BC2015} for the justification in the stationary case. An analogous reasoning works in our setting.

Also, from the domination (eventual contraction of the upper-bound ratio in (\ref{e: comparison to domination in proof of fiber contraction in Grassmannian})), the conorm of $Df_{[1:n]}$ over $TM$ is comparable to the conorm of this transformation when restricted to the complementary cone field $C^*$. That is, there is a $c_3>0$ such that 
\begin{equation}\label{e: comparison in proof of fiber contraction for Grassmannian}
  m\left( D_yf_{[1:n]}\right)\geq c_3m\left(D_yf_{[1:n]}\restriction_{Df_{[1:n]}^{-1}\left( C^*(f_{[1:n]}(y))\right)}\right)
\end{equation}
for any $n\in\mathbb N$, any $n$-many maps $f_1,\cdots, f_n\in \mathcal F$, and any $y\in U\cap\bigcap_{i=1}^nf_{[i:n]}^{-1}(U)$. Again, see~\cite[Lemma~2.8]{BC2015} for the analogous statement in the stationary setting. 

Now, let $n\in \mathbb N$ and $f=f_{[1:n]}\in\mathcal F^n$. Suppose $x\in U\cap\bigcap_{i=1}^nf_{[1:i]}(U)$, and set $y:=f^{-1}(x)\in U\cap\bigcap_{i=1}^nf_{[i:n]}^{-1}(U)$. Let $L\in\PROJECTION^{-1}(y)\cap \hat U$ and suppose $\hat w\in T_L G$ is a unit vector tangent to $\PROJECTION^{-1}(y)$. Then, 
\begin{align*}
    \left\|D\hat f \hat w\right\|\cdot \left|D_{x} f^{-1}\right|&= \frac{\left\|D\hat f \hat w\right\|}{m\left(D_y f\right)} \\
    &\leq c_3^{-1} \frac{\left\|D\hat f \hat w\right\|}{m\left(D_yf\restriction_{Df^{-1}\left(C^*(f(y)) \right)}  \right)} 
    &&\text{by \eqref{e: comparison in proof of fiber contraction for Grassmannian},} \\
    &\leq c_3^{-1} c_1 \frac{\left| D_y f \restriction_{Df^{-1}\left(C^*(f(y))\right)} \right|}{m\left(D_y f\restriction_{C(y)}\right)\cdot m\left(D_yf\restriction_{Df^{-1}\left(C^*(f(y)) \right)}  \right)} 
    &&\text{by \eqref{e: comparison to domination in proof of fiber contraction in Grassmannian},}\\
    &\leq c_3^{-1}c_1c_2\mu^{-n} 
    &&\text{by \eqref{e: bunching in proof of fiber contraction for Grassmannian}.}
\end{align*}
This suffices for the desired estimate.
\end{proof}

If we denote $\hat {\mathcal F}:=\left\{\hat f: f\in\mathcal F\right\}$, we now show that $\hat{\mathcal F}$ eventually contracts a two-di\-men\-sion\-al cone field in $TG$ over $\hat U$. We encourage the reader to compare with~\cite[Proposition~2.15]{BC2015}, as the result is analogous, but we offer a different presentation of the proof. Namely, they adjust the underlying metric on $G$ to construct a cone field, while we construct a cone field with the original underlying metric on $G$ defined from before. See also~\cite[p.~32]{HPSInvariantManifolds} for a similar type of cone field construction. 

\begin{lemma}\label{appendix two dimensional cone field in Grassmannian}
    For each $\gamma>0$, consider the two-dimensional continuous cone field $\hat C_\gamma\subset TG$ over $\hat U$, transverse to $\VERTICAL$, defined by 
       \begin{equation}\label{equation of horizontal cones}
       \hat C_\gamma (L):=\left\{\hat v=\hat v_1+\hat v_2:  \hat v_1\in\HORIZONTAL_L, \ \hat v_2\in\VERTICAL_L, \ \left\| \hat v_2 \right\|\leq \gamma \left\| \hat v_1 \right\|  \right\}.
   \end{equation}
   If $\gamma$ is sufficiently large, then $\hat{\mathcal F}$ eventually contracts $\hat C_\gamma$.
\end{lemma}
\begin{proof} By Lemma~\ref{appendix fiber contraction}, there are $\mu>1$ and $n_0\in\mathbb N$ so that for any $n\geq n_0$, if $f=f_{[1:n]} \in\mathcal F^{n}$ and $x\in U\cap\bigcap_{i=1}^{n}f_{[1:i]}(U) $, for $L\in\PROJECTION^{-1}(f^{-1}(x))\cap \hat U$, we have
\begin{equation}\label{e: fiber contraction in construction of 2D cone field lemma}
    \left\| D_L\hat f \restriction_{T\PROJECTION^{-1}(f^{-1}(x))}  \right\|\cdot \left|D_{x}f^{-1} \right|\leq \mu^{-n}.
\end{equation}
Set
$$B:=\sup\left\{\max\left\{\|\hat f\|_{C^1(\hat{U})} , \|\hat{f}^{-1}\|_{C^1(\hat{U})}\right\} : f\in\bigcup_{k=n_0}^{2n_0}\mathcal F^k\right\},$$
and choose $\gamma$ so large that 
    $$\gamma>\frac{B^2}{1-\mu^{-1}}.$$
    Let $n\in\{n_0,\dots, 2n_0\}$, $f:=f_{[1:n]}\in \mathcal F^{n}$, $L\in \hat U\cap\bigcap_{i=1}^n \hat f_{[1:i]}(\hat U)$, and $\hat v\in \hat C_\gamma(\hat{f}^{-1}(L))$. Writing $\hat v=\hat v_1+\hat v_2$ with $\hat v_1\in\HORIZONTAL_{\hat{f}^{-1}(L)}$ and $\hat v_2\in\VERTICAL_{\hat{f}^{-1}(L)}$, we can decompose
    $$D_{\hat{f}^{-1}(L)}\hat f(\hat v_1)=\hat w_1+\hat w_2,$$
    where $\hat w_1\in\HORIZONTAL_{L}$ and $\hat w_2\in\VERTICAL_{L}$. Since $\hat f$ preserves fibers, we know that $D_{\hat{f}^{-1}(L)}\hat f\left(\hat v_2\right)\in\VERTICAL_{L}$, so it is needed to show that 
    $$\left\|\hat w_2+D_{\hat{f}^{-1}(L)}\hat f \hat v_2\right\|< \gamma \left\|\hat w_1 \right\|.$$
    First, we notice that from \eqref{comparison of projection}, if $x=\PROJECTION(L)$, then $f^{-1}(x)=\PROJECTION(\hat{f}^{-1}(L))$ and
    \begin{align*} 
        \left\| \hat v_1 \right\|=\left|D_{\hat{f}^{-1}(L)}\PROJECTION\left(\hat v_1\right) \right|&=\left| D_{x}f^{-1}\circ D_{f^{-1}(x)} f \circ D_{\hat{f}^{-1}(L)}\PROJECTION \left(\hat v_1\right)\right|\\
        &=\left| D_{x}f^{-1}\circ D_{L}\PROJECTION\circ D_{\hat{f}^{-1}(L)}\hat f\left(\hat v_1 \right)  \right|\\
        &\leq \left|D_{x}f^{-1}\right|\cdot \left|D_{L}\PROJECTION\circ D_{\hat{f}^{-1}(L)}\hat f\left(\hat v_1 \right)\right|=\left|D_{x}f^{-1}\right|\cdot \left\| \hat w_1 \right\|,
    \end{align*}
    where the last equality follows since $D\PROJECTION\left(\hat w_1+\hat w_2\right)=D\Pi\left(\hat w_1\right)$. This gives
\begin{align*}
    &\left\| \hat w_2+D_{\hat{f}^{-1}(L)}\hat f \hat v_2 \right\|\leq B\left\|\hat v_1 \right\|+\left\|D_{\hat{f}^{-1}(L)}\hat f\restriction_{T\PROJECTION^{-1}(f^{-1}(x))} \right\| \left\|\hat v_2\right\|\\
    &\leq B^2 \left\|\hat w_1\right\|+\gamma \left\|D_{\hat{f}^{-1}(L)}\hat f\restriction_{T\PROJECTION^{-1}(f^{-1}(x))} \right\|  \left\|\hat v_1\right\|\\
    &\leq B^2 \left\|\hat w_1\right\|+\gamma \left\|D_{\hat{f}^{-1}(L)}\hat f\restriction_{T\PROJECTION^{-1}(f^{-1}(x))} \right\| \left| D_{x}f^{-1} \right| \cdot \left\|\hat w_1\right\|\\
    &\leq \left(B^2+\gamma\mu^{-n}\right)\left\|\hat w_1\right\|<\gamma \left\|\hat w_1\right\|,
\end{align*}
where the second-to-last inequality follows from \eqref{e: fiber contraction in construction of 2D cone field lemma}. By the choice of $\gamma$, contraction of the cone field follows in this case.  If $n\geq n_0$ is arbitrary, then as
$$n=qn_0+r=(q-1)n_0+(n_0+r)$$
for some $q\geq 1$ and $r\in\{0,1,\dots, n_0-1\}$, an inductive application of the contraction in the previous case gives contraction of the cone field here. 
\end{proof}

Recall that we are again supposing that the collection of maps $\mathcal F$ is \underline{finite}. For a sequence $\overline f\in \mathcal F^{\mathbb N}$, $\overline f=(f_n)$, and a compact set $K\subset \text{int}(U)$, set
\begin{equation}
    \hat{\Lambda}\left(\overline f, K\right):=\bigcap_{n=1}^{\infty} \hat f_{[1:n]}\left(\hat K\right),
\end{equation}
where  $\hat K$ is the set of one-dimensional subspaces contained in the cone field $C$ restricted over $K.$
By Lemma~\ref{appendix intersection of cone lemma}, we have 
\begin{equation}\label{intersection with fiber is unique equation}
    \hat {\Lambda}\left(\overline f, K\right)\cap \PROJECTION^{-1}(\PROJECTION(L))=\{L\},
 \end{equation}
for all $L\in\hat {\Lambda}\left(\overline f, K\right)$. By Remark~\ref{appendix remark on uniform contraction of cones for finite set}, Lemma~\ref{appendix intersection of cone lemma},  and Lemma~\ref{appendix two dimensional cone field in Grassmannian}, for any $\gamma>0$ sufficiently large, if $L\in \hat \Lambda\left(\overline f, K\right)$ and we define
\begin{equation}
    \hat E^c\left(L,\overline{f},K\right):=\bigcap_{n=1}^{\infty}D\hat f_{[1:n]}\left(\hat C_\gamma\left(\hat f^{-1}_{[1:n]}(L)\right)\right),
\end{equation}
then $\hat E^c\left(\overline f, K\right):=\bigsqcup_{L\in \hat \Lambda\left(\overline f, K\right)} \hat E^c\left(L,\overline{f} ,K\right)$ is a two-dimensional continuous plane field in $TG$ over $\hat {\Lambda}\left( \overline f, K\right)$. Here, $\hat C_\gamma$ is the cone field defined by the cones from \eqref{equation of horizontal cones}, and the set $\hat E^c\left(\overline f, K\right)$ is independent of large $\gamma$, since $\hat C_{\gamma}\subset \hat C_{\gamma'}$ for $\gamma<\gamma'$. We now study some properties of this continuous plane field.

\subsection{Tangent Sets and Center Plane Fields}

First, we discuss the notion of tangent sets for arbitrary compact sets of a manifold. 

\begin{definition}
Let $M$ be a smooth Riemannian $d$-manifold and $\Lambda\subset M$ be compact. At each point $p\in\Lambda$, the \emph{tangent set} $T_p\Lambda$ is defined as follows. 
For any chart $(U,\varphi\colon U\to\mathbb R^d)$ centered at $p$, and for $\varepsilon>0$, one considers the compact set
\begin{equation}
\label{definition of tangent set}
    \tau_\varepsilon=\overline{\left\{v\in\mathbb R^d : \exists q,q'\in\varphi(\Lambda)\cap B_p(\varepsilon);\ q\neq q'\text{ and }v=\frac{q-q'}{|q-q'|}\right\}}.
\end{equation}
One denotes by $\tau_0$ the intersection $\bigcap_{\varepsilon>0}\tau_\varepsilon$ and by $T$ the linear subspace of $\mathbb R^d$ generated by $\tau_0$. The pullback $T_p\Lambda:=(D_p\varphi)^{-1}(T)$ does not depend on the choice of the chart $\varphi$. We set $T\Lambda:=\bigcup_{p\in\Lambda}T_p\Lambda$ which is a subset of $TM\restriction_{\Lambda}$.
\end{definition}

We first work with a particular setting that will closely resemble that of the lifted dynamics on the Grassmannian bundle. 

Set $M:=\mathbb R^2_{xy}\times S^1_z$, and refer to $\mathbb R^2_{xy}$ as the horizontal direction and $S^1_z$ as the vertical direction. Let $\PROJECTION_z: M\to \mathbb R^2_{xy}$ be the projection map. Assign a Riemannian metric on $M$ so that each fiber of $\PROJECTION_z$ has length 1.

Let $\mathcal F$ be a $C^1$-compact collection of diffeomorphisms of $M$ that contracts a continuous two-dimensional cone field $C$ that is transverse to the vertical direction, over some neighborhood $U$, and that the differential of each map leaves the vertical direction invariant, and is contracting in this vertical direction over $U$. Moreover, we assume that $U$ is a continuous band of $M$ in the sense that there are uniform $0<b'<b<1$ such that for any $p\in M$, the intersection $U\cap \PROJECTION_z^{-1}\left(\PROJECTION_z(p)\right)$ is an interval of length in $\left(b', b\right)$, and these intervals vary Lipschitz continuously in $p$. 

Let $V\subset U$ be a compact set. By Lemma~\ref{appendix intersection of cone lemma}, for any sequence $\overline f\in\mathcal F^{\mathbb N}$ and $p\in \Lambda\left(\overline f, V\right)$, the set 
\begin{equation}
    E^c\left(\overline f, p\right):= \bigcap_{n=1}^\infty Df_{[1:n]}\left(C\left(f_{[1:n]}^{-1}(p)\right) \right)
\end{equation}
is a plane contained in $T_pM$, that varies continuously in $p$, and is transverse to the vertical direction. As a further consequence, $\mathcal F^{-1}$ contracts the complementary cone field $C^*$ and (eventually) expands vectors from it. We denote $E^c\left(\overline f, V\right):=\bigsqcup_{p\in \Lambda\left(\overline f, V\right)}E^c\left(\overline f, p\right).$

We prove
\begin{proposition}\label{prop: tangent set in center plane field - model}
    Let $V\subset U$ be a compact set, and suppose that for any sequence $\overline f\in \mathcal F^{\mathbb N}$, we have
\begin{equation}\label{e: fiber intersection unique - model problem}
\Lambda\left(\overline f, V\right)\cap  \PROJECTION^{-1}_z\left(\PROJECTION_z(p)\right)  =\{p\},
\end{equation}
for all $p\in \Lambda\left(\overline f, V\right)$. Then, 
\begin{equation}\label{e: tangent set in center plane field - model}
  T\Lambda\left(\overline f, V\right) \subset E^c\left(\overline f, V\right)
\end{equation}
for all $\overline f \in \mathcal F^{\mathbb N}$. 
\end{proposition}
\begin{proof}
    Suppose for a contradiction that there is a sequence $\overline f$ for which \eqref{e: tangent set in center plane field - model} does not hold. We will show that there is then a sequence in $\mathcal F^{\mathbb N}$ for which \eqref{e: fiber intersection unique - model problem} does not hold, obtaining a contradiction. 

    By assumption, there is some $p\in \Lambda\left(\overline f, V\right)$ and two sequences $(p_n), (q_n)$ of $\Lambda\left(\overline f, V\right)$ that converge to $p$ and for which $\frac{p_n-q_n}{|p_n-q_n|}\rightarrow v$, where $v$ is some vector not in $E^c\left(\overline{f}, V\right)$. By replacing $(p,v)$ with the future iterates of the first few elements of our sequence $\overline f$, we may assume that $v\in\mathrm{int}(C^*(p))$.

    Fix $\epsilon>0$ small so that $B_\epsilon\left( V\right)\subset U$. By ($C^0$-)compactness of $\mathcal F$, there is a $\delta\in(0,\epsilon)$ so that 
    \begin{equation}\label{e: continuity in tangent set argument}
      f^{-1}\left(B_{\delta}(q)\right)   \subset B_{\epsilon}\left(f^{-1}(q)\right),
    \end{equation}
    for all $q\in V$ and $f\in \mathcal F$. 
    
    Next, we see that the lengths of curves tangent to $C^*$, that are contained in $U$, are comparable to the distance between its endpoints. Precisely, for any curve $\kappa$ in $U$ tangent to $C^*$, denoting its endpoints by $s$ and $t$, since $C^*$ is one-dimensional, we have 
    \begin{equation}\label{e: length of curve comparable to distance of endpoints in tangent set argument}
      c^{-1}\leq  \frac{\mathrm{length}(\kappa)}{d(s,t)}\leq c,
    \end{equation}
    where $c>0$ only depends on  $b,b'$, and the (geometry of the) cone field $C^\ast$. Again, we may assume the cones of $C^*$ are thin, by replacing by some future iterates, if needed. The exact amount of thinness is dependent on the Lipschitz dependence of the lengths of the intervals of $U\cap \Pi_z^{-1}\left(\Pi_z(p)\right)$ in $p$. 
    Namely, since $\kappa$ is a curve tangent to $C^\ast$, the length of $\kappa$ is bounded above by its vertical displacement (up to a constant). If the curve is long enough, this displacement is controlled by the distance between the endpoints. This is because on a fiber, the endpoints cannot be arbitrarily close to each other, and if endpoints are arbitrarily close in fiber coordinates, then the curve must have passed through fibers horizontally. The Lipschitz dependence of fiber lengths yields that this control is linear, and hence gives \eqref{e: length of curve comparable to distance of endpoints in tangent set argument}.

    \begin{claim}
    Let $\overline g\in \mathcal F^{\mathbb N}$ and suppose that $\kappa$ is a curve contained in $U$, with endpoints $s,t\in \Lambda\left(\overline g, V\right)$, and tangent to $C^\ast$. If $k\ge 0$ is the largest integer such that 
       \begin{equation}
       \label{e: curve remaining short condition}
           \left(g^{-1}\right)_{[k:1]}(\kappa)\subset U,
       \end{equation}
    then we have 
\begin{equation}
   \frac{\delta}{c^2} \leq d\left(\left(g^{-1}\right)_{[k:1]}(t), \left(g^{-1}\right)_{[k:1]}(s)\right). 
\end{equation}

    \end{claim}

    \begin{proof}
    \renewcommand*{\qedsymbol}{\(\blacksquare\)}
        Suppose for a contradiction that 
        \begin{equation}
            d\left(\left(g^{-1}\right)_{[k:1]}(t), \left(g^{-1}\right)_{[k:1]}(s)\right)<\frac{\delta}{c^2}.
        \end{equation}
        By assumption, $\left(g^{-1}\right)_{[k:1]}(\kappa)$ is tangent to $C^*$, and given that $\left(g^{-1}\right)_{[k:1]}(t), \left(g^{-1}\right)_{[k:1]}(s)$ are the endpoints of $\left(g^{-1}\right)_{[k:1]}(\kappa)$, \eqref{e: length of curve comparable to distance of endpoints in tangent set argument} implies
        \begin{equation}
        \mathrm{length}\left(\left(g^{-1}\right)_{[k:1]}(\kappa)  \right)<\frac{\delta}{c}.
        \end{equation}
        However, this means that any other sub-curve of $\left(g^{-1}\right)_{[k:1]}(\kappa)$ has length less than $\frac{\delta}{c}$, and hence, by \eqref{e: length of curve comparable to distance of endpoints in tangent set argument} again, the distance between any two points on $\left(g^{-1}\right)_{[k:1]}(\kappa)$ is less than $\delta$. Now, as $\left(g^{-1}\right)_{[k:1]}(t)\in V$, \eqref{e: continuity in tangent set argument} implies that $\left(g^{-1}\right)_{[k+1:1]}(\kappa)\subset B_{\epsilon}(V)\subset U$, a contradiction to the maximality of $k$. 
    \end{proof}

    Notice that by the (eventual) expansion of vectors from $C^*$ by $\mathcal F^{-1}$, the length of $(g^{-1})_{[k:1]}(\kappa)$ along the vertical direction increases exponentially in $k$, thus exceeding $b$ eventually. Hence there is a \emph{finite} maximal $k$ with \eqref{e: curve remaining short condition}. Moreover, this $k$ goes to infinity when the diameter of the initial curve $\kappa$ goes to zero, thanks to the uniform boundedness of the $C^1$ norms of maps from $\mathcal F^{-1}$.

    Given $m\in \mathbb N$, we define
    \begin{equation}
        \Lambda_m\left(\overline f, V\right):=V\cap \left(\bigcap_{i=m}^{\infty}f_{[m:i]}(V)\right).
    \end{equation}
    We use the previous claim to prove 
    \begin{claim}

    There is a sequence $(k_n)$, $k_n\in\mathbb N$, with $k_n\rightarrow\infty$, and sequences of points $\left(p^*_n\right)$ and $\left(q^*_n\right)$ in $V$ such that $p_n^\ast,q_n^\ast\in\Lambda_{k_n+1}\left(\overline f, V\right)$ for $n\ge 1$, and for which
        \begin{itemize}
            \item $d\left(p^*_n, q^*_n\right)\ge\frac{\delta}{c^2}$
            \item $\mathrm{dist} \left(\Pi^{-1}_z \left(\PROJECTION_z \left(p^*_n\right)\right), \Pi^{-1}_z \left(\PROJECTION_z \left(q^*_n\right)\right)  \right)\rightarrow 0$ as $n\rightarrow \infty$
        \end{itemize}
    \end{claim}

    \begin{proof}
    \renewcommand*{\qedsymbol}{\(\blacksquare\)}

    By assumption, we know that the line segment $[p_n,q_n]$ is tangent to $C^*$ for large enough $n$. Let us set $k_n$ to be the largest integer such that  $\left(f^{-1}\right)_{[k_n:1]}\left([p_n, q_n]\right)\subset U$ . We see that $k_n\rightarrow \infty$ as $n\rightarrow \infty$. 
       Thus, $\left(f^{-1}\right)_{[k_n:1]}\left([p_n, q_n]\right)$ is tangent to an exponentially thin cone field around the vertical direction. 
       In particular, this curve itself has small distance from both vertical fibers $\PROJECTION_z^{-1}(\PROJECTION_z(p_n^\ast))$ and $\PROJECTION_z^{-1}(\PROJECTION_z(q_n^\ast))$, where $p_n^*:= \left(f^{-1}\right)_{[k_n:1]}(p_n)$ and $q_n^*:=\left(f^{-1}\right)_{[k_n:1]}(q_n)$. It follows that the sequences $\left(p_n^*\right)$ and $\left(q_n^*\right)$ satisfy the desired properties, along with $p_n^*, q_n^*\in \Lambda_{k_n+1}\left(\overline f, V\right)$.
    \end{proof}

As a consequence, by the compactness of $V$ and $\mathcal F$, there is a limit point $\left(p^*, q^*, \overline g\right)\in V^2\times \mathcal F^{\mathbb N}$ of $\left(p^*_n, q^*_n, \left(f_i\right)_{i=k_n+1}^{\infty}\right)$. It is readily checked that $p^*, q^*\in \Lambda\left(\overline g, V\right)$, but $p^*\in \PROJECTION^{-1}_z \left(\PROJECTION_z \left(q^*\right)\right)$ and $d\left(p^*, q^*\right)\geq \frac{\delta}{c^2}>0$, a contradiction to \eqref{e: fiber intersection unique - model problem}. 
\end{proof}

\subsubsection{Tangent Sets in the Grassmannian}\label{appendix ss: Tangent Sets}

As an application, with the notations given at the end of Section~\ref{ss: Lifted Dynamics in the Grassmannian Bundle of a Surface}, this demonstrates 

\begin{proposition}\label{tangent set contained in center plane field}
    Let $\mathcal F$ be finite, and suppose $\mathcal{F}^{-1}$ satisfies a common cone condition with respect to $C$. 
For any sequence $\overline f\in \mathcal F^{\mathbb N}$ and compact set $K\subset \text{int}(U)$, we have
\begin{equation}\label{e: tangent set contained in plane field}
    T\hat \Lambda\left(\overline f,K\right)\subset \hat E^c\left(\overline f, K \right).
\end{equation}
\end{proposition}
\begin{proof}[Sketch of Proof]
    The situation is much the same as Proposition~\ref{prop: tangent set in center plane field - model}, after using charts. Namely, the fibers of $G$ can be identified with $S^1$, and are invariant under each map of $\hat{\mathcal F}$. The intersection of $\hat U$ with the fibers is (locally) a collection of continuously varying vertical intervals that have lengths with uniform upper and lower bounds contained in $(0,1)$. While the intervals here may only vary continuously, due to the uniform cone condition of $\mathcal F$ over $C$, we may instead choose a smoothly varying cone field $C'$ that approximates $C$, and for which $\mathcal F$ satisfies a common cone condition over $C'$. In this case, the limiting stable spaces are the same, and one now considers the set $\hat U'\subset G$ of one-dimensional subspaces in $C'$.

    By Lemma~\ref{appendix fiber contraction}, $\hat{\mathcal F}$ (eventually) contracts the directions tangent to the fibers of $G$, over $\hat U$. Lemma~\ref{appendix two dimensional cone field in Grassmannian} also gives $\hat C_{\gamma}$ as a continuous two-dimensional cone field over $\hat U$ that is transverse to the fibers of $G$ and is (eventually uniformly) contracted by $\hat {\mathcal F}$. Lastly, \eqref{intersection with fiber is unique equation} is exactly the condition given by \eqref{e: fiber intersection unique - model problem}. 
\end{proof}

\section{Existence and Regularity of Non-stationary Stable Laminations}\label{appendix section: Existence and Regularity of Non-stationary Stable Laminations}

Let $\overline f=(f_n)$ be a sequence of $C^1$ diffeomorphisms. Let us define 
\begin{equation}\label{e: global stable manifold appendix}
    W^s\left(\overline f, x\right):=\left\{y\in M : \lim\limits_{n\rightarrow \infty}d\left(f_{[n:1]}(x), f_{[n:1]}(y)\right)=0\right\}.
\end{equation}
For a compact set $V\subset M$, define 
$$\Lambda^s\left(\overline f,V\right):=\bigcap_{n=1}^{\infty} \left(f^{-1}\right)_{[1:n]}\left(V\right).$$

We state a version of the Stable Manifold Theorem which follows from standard theory of random hyperbolic dynamics (see, for example, \cite{Ar1998}), or arguments similar to the version presented in~\cite[Chapter 6]{KH1995}, or that of~\cite[\S{4}]{CP2015}. 
\begin{appendix theorem}\label{appendix stable manifold theorem}
    Suppose that $\mathcal F$ is a compact (in the $C^1$ topology) collection of maps that satisfy a common cone condition with respect to a $d$-dimensional continuous cone field $C$, over a neighborhood of a compact set $V$. Then, there exist $\epsilon>\epsilon'>0$, $c>0$, $\mu>1$ so that for any sequence $\overline f=(f_n)$, $f_n\in \mathcal F$, and for each $x\in \Lambda^s\left(\overline f,V\right)$, we have 
    \begin{itemize}
    
        \item $W^s\left(\overline f, x\right)$ is the image of a $C^1$ injective $d$-dimensional immersion over $\mathbb R^d$ that is tangent to 
        $$E^s\left(\overline f, x\right):=\bigcap_{n=1}^\infty D\left(f^{-1}\right)_{[1:n]}\left(C\left(f_{[n:1]}(x)\right)\right)$$
        at $x$.
        \item $y\in W^s\left(\overline f, x\right)$ if and only if $W^s\left(\overline f, x\right)=W^s\left(\overline f, y\right)$.
        \item Denoting the $\epsilon$-disk of $W^s\left(\overline f, x \right)$ by $W^s_\epsilon\left(\overline f, x \right)$, we have $\mathrm{diam}\left( W^s _{\epsilon}\left(\overline f, x \right)\right)\geq \epsilon '$ and 
        \begin{equation}
            \mathrm{diam}\left(f_{[n:1]}\left( W^s _{\epsilon}\left(\overline f, x \right)\right) \right)\leq c\mu^{-n}.
        \end{equation}
        \item The $\epsilon$-disk of $W^s\left(\overline {f}, x \right)$ varies continuously in $x$ in the $C^1$ topology.
    \end{itemize}
\end{appendix theorem}

We now show that when $\mathcal F$ is a finite collection of $C^2$ maps, such stable laminations can be (locally) extended to a $C^1$ foliation. This result is classical for uniformly hyperbolic diffeomorphisms~\cite{HP1970}, but has not been fully addressed in the non-stationary case. It was recently addressed for non-stationary systems of codimension one Anosov diffeomorphisms in~\cite{Lu2026}.  

To prove this, we will use a strategically formulated version of the Whitney Extension Theorem provided by C. Bonatti and S. Crovisier in~\cite{BC2015}. 
\begin{proposition}[{\cite[Theorem~1]{BC2015}}]\label{Extension Lemma} Let $M$ be a smooth Riemannian manifold. Suppose $\Lambda \subset M$ is compact, and $p\mapsto E(p)\subset T_pM$ is a continuous $d$-dimensional subbundle over $\Lambda$, such that $T_p\Lambda\subset E(p)$, for all $p\in \Lambda$. Then, there is a $d$-dimensional compact $C^1$ submanifold $S\subset M$, with boundary, that contains $\Lambda$ in its interior and is tangent to $E(p)$ for all $p\in \Lambda$.
\end{proposition}

We are now able to prove

\begin{appendix theorem}\label{appendix t: regularity of foliation}

Under the assumptions of Theorem~\ref{appendix stable manifold theorem}, if $M$ is a surface and $\mathcal F$ is a finite collection of $C^2$ diffeomorphisms, then there is an $\epsilon=\epsilon(V,\mathcal F)>0$ so that for any $\overline f\in\mathcal  F^{\mathbb N}$, the set
    \begin{equation}
        W^s_{\epsilon}\left(\overline f, V\right):=\bigcup_{x\in \Lambda^s\left(\overline f, V\right)} W^s_\epsilon\left(\overline f, x\right)
    \end{equation}
    can be included into a $C^1$ foliation. 
\end{appendix theorem}

\begin{proof}
    For $\epsilon>0$ small, by the third item of Theorem~\ref{appendix stable manifold theorem}, the collection of curves $W^s_{\epsilon}\left( \overline f; V\right)$ is contained in $\Lambda^s\left(\overline f, K\right)$ for some compact $K\supset V$ contained in the $\epsilon$-neighborhood of $V$. Moreover, by shrinking $\epsilon$ if needed, we may assume that $\mathcal F$ satisfies a common cone condition with respect to a continuous one-dimensional cone field $C$, defined over $K$. By Lemma~\ref{appendix intersection of cone lemma}, for each $p\in \Lambda^s\left(\overline f, K \right)$, the stable direction 
\begin{equation}
\label{e: extended stable directions}
   E^s\left(\overline f,p\right):=\bigcap_{n= 1}^\infty Df_{[n:1]}^{-1}\left( C\left(f_{[n:1]}(p)\right) \right) 
\end{equation}
exists and is a one-dimensional vector space contained in $C(p)$, varying continuously in $p$.

We lift to the one-Grassmannian bundle of $M$. Let $G:=\mathrm{Gr}_1\left(TM\right)$ with projection map $\PROJECTION:G\rightarrow M$. For each $f\in\mathcal F$, let $\hat f: G\rightarrow G $ be the induced action of $Df$,
 and let $\hat K\subset G$ be the set of one-dimensional spaces that are contained in $C$ over $K$. Using the notation discussed after Lemma~\ref{appendix two dimensional cone field in Grassmannian}, if we set
 \begin{equation}
     \hat \Lambda^s\left(\overline f, K\right):=\bigcap_{n=1}^{\infty} \hat f^{-1}_{[n:1]}\left(\hat K\right) ,
 \end{equation}
  then it follows that $\PROJECTION\restriction_{\hat \Lambda^s\left(\overline f, K\right)}$ is a homeomorphism onto $\Lambda^s\left(\overline f, K\right)$, which sends $E^s\left(\overline f, p\right)$ to $p$.

From the cone condition, Lemma~\ref{appendix two dimensional cone field in Grassmannian}, and Remark~\ref{appendix remark on uniform contraction of cones for finite set}, there is a continuous two-dimensional cone field $\hat C^c\subset T_{\hat K}G$, transverse to the fibers of $G$, that is eventually contracted by $\hat{ \mathcal F}^{-1}$.  From Lemma~\ref{appendix intersection of cone lemma}, it follows that for each $L\in \hat \Lambda^s\left(\overline f, K\right)$, we have that
\begin{equation}
    \hat E^c\left(\overline f, L\right):=\bigcap_{n=1}^{\infty} D\hat f_{[n:1]}^{-1}\left( \hat C^c\left(\hat f_{[n:1]}(L)\right)\right)
\end{equation}
is a two-dimensional space contained in $\hat C^c(L)$ that varies continuously in $L$. Also, by Proposition~\ref{tangent set contained in center plane field}, the tangent set $T_L\hat \Lambda^s\left(\overline f, K\right)$ of $\hat \Lambda^s\left(\overline f, K\right)$ at $L$ is contained in $\hat E^c\left(\overline f, L\right)$, for all $L$.

By Proposition~\ref{Extension Lemma}, there is a two-dimensional $C^1$ submanifold $\hat S\subset G$, with boundary, that contains $\hat \Lambda^s\left(\overline f, K\right)$ in its interior. As the plane field $\hat{E}^c\left(\overline f\right)$ is transverse to the fibers of $G$, and the restricted projection $\PROJECTION\restriction_{\hat \Lambda^s\left(\overline f, K\right)}$ is a homeomorphism, by working in a small neighborhood of $\hat \Lambda^s\left(\overline f,K\right)$ in $\hat S$ if needed, we can assume that the projection $\PROJECTION$ restricted to $\hat S$ is injective. Such directions in $TG$ define a one-dimensional distribution on the surface $M$, which integrates to a unique one-dimensional foliation $\mathbb F$, by the Frobenius theorem. 

By construction, notice that $\hat S$ contains $E^s\left(\overline f, p\right)$ for any $p\in \Lambda^s\left(\overline f, K\right)$, so in particular, any curve tangent to $E^s\left(\overline f,K\right):=\bigsqcup_{p\in \Lambda^s\left(\overline f, K\right)} E^s\left(\overline f, p\right)$ must necessarily be contained in the foliation $\mathbb F$. Namely, it contains the collection of curves $W^s_{\epsilon}\left(\overline f, V\right)$.
\end{proof}

\begin{remark}
    The same result holds if we instead suppose that $\mathcal F$ is a $C^2$-compact set over a relatively compact neighborhood of $V$, and satisfies a common cone condition. We only state the results for finite collections $\mathcal F$, since that is what is needed for our purposes. 
\end{remark}

\footnotesize

\bibliographystyle{abbrv}
\bibliography{refs_proper_title_case}

\newcommand{\Addresses}{{
  \bigskip
  \footnotesize
  \textsc{CNRS, IRMAR - UMR 6625, Universit{\'e} de Rennes, Rennes Cedex 35042, France}\par\nopagebreak
  \textit{E-mail address}: \texttt{seung-uk.jang@univ-rennes.fr}\\
  \\
  \indent\textsc{Department of Mathematics, The Ohio State University, Columbus OH 43210, USA}\par\nopagebreak
  \textit{E-mail address}: \texttt{luna.165@osu.edu}

}}

\Addresses

\end{document}